\documentclass[british, 11pt]{article}

\usepackage[british]{babel}
\usepackage{amsmath,amssymb,enumerate,amsthm}
\usepackage{nccmath}
\usepackage[mathlines]{lineno}
\usepackage{cite}
\usepackage[latin1]{inputenc}
\usepackage[T1]{fontenc}
\usepackage{nicefrac}

\usepackage{psfig,labelfig}
\usepackage{graphicx}
\usepackage{epsfig} %

\newtheorem{thm}{Theorem}[section]
\newtheorem{cor}[thm]{Corollary}
\newtheorem{lem}[thm]{Lemma}

\theoremstyle{definition}
\newtheorem{defi} [thm]{Definition}
\newtheorem{rem} [thm]{Remark}
\newtheorem*{remm}{Remark}

\usepackage{color} 
\definecolor{darkblue}{rgb}{0.05, 0.15, 0.76}
\definecolor{darkgreen}{rgb}{0.18,0.60,0.12}
\definecolor{darkyellow}{rgb}{0.99,0.67,0.00}

\DeclareMathOperator{\C}{\mathbb{C}}
\DeclareMathOperator{\R}{\mathbb{R}}
\DeclareMathOperator{\Z}{\mathbb{Z}}
\DeclareMathOperator{\N}{\mathbb{N}}
\DeclareMathOperator{\Sh}{\mathbb{S}}
\DeclareMathOperator{\sy}{sys}
\DeclareMathOperator{\dist}{dist}
\DeclareMathOperator{\capa}{cap}
\DeclareMathOperator{\area}{area}
\DeclareMathOperator{\inter}{Int}
\DeclareMathOperator{\modl}{mod}
\newcommand{\ph}{ \varphi}%

\newcommand{\defeq}{\overset{\text{def}}{=}}

\newcommand{\duc}[1]{\breve{#1}}%

\newcommand{\sdl}{\textup{sdl}}

\title{Harmonic collar forms on translation surfaces}
\author{Peter Buser, Eran Makover and Bjoern Muetzel}

\begin{document}
\maketitle
\begin{abstract}
In this paper we provide estimates for the energies of certain integral harmonic 1-forms on a translation surface $S$. These forms represent cohomology classes associated with non-separating simple closed geodesics and admit representatives whose supports are collars around these curves. By estimating the capacities of these collars, we give bounds on the lengths of lattice vectors in the Jacobian $J(S)$ of $S$.  
\end{abstract}

\tableofcontents

\section{Introduction}

\textit{Translation surfaces} are closed flat surfaces $S$ with singularities or cone points $(p_i)_{i=1 ,\ldots, n}$ with cone angle $2\pi \cdot (k_i+1)$ at $p_i$, where $k_i \in \N$. The number $k_i$ is the order of the cone point and the number
\begin{equation}
   \Theta_i = 2\pi k_i
\label{eq:essconeangle}
\end{equation}
shall be called the \emph{essential cone angle} at $p_i$ (so that ordinary points have essential cone angle zero). Translation surfaces have been intensively studied from the perspective of dynamical systems, algebraic geometry and geometric group
theory for about 40 years now, see for example \cite{ma},\cite{wr} and \cite{zo} for overview articles.\\
In this article we restrict ourselves to closed translation surfaces of genus $g \geq 2$. It follows from the Euler characteristic of the surface that 
\begin{equation}
      \sum_{i=1}^n k_i = 2g-2.
\label{eq:Euler}
\end{equation}
The moduli space $\mathcal{M}^{tr}_g$ of  translation surfaces of genus $g \geq 2$ is an analytic orbifold of real dimension $8g-6$. As a consequence of \eqref{eq:Euler},  $\mathcal{M}^{tr}_g$ can be subdivided into admissible  \textit{strata} $\mathcal{H}(k_1 ,\ldots, k_n)$, consisting of those surfaces for which the orders $(k_i)_{i=1 ,\ldots, n}$ of the singularities satisfy Equation \eqref{eq:Euler}. Each $\mathcal{H}(k_1 ,\ldots, k_n)$ is an analytic suborbifold, sometimes also denoted by $\mathcal{M}(\mathcal{H}(k_1 ,\ldots, k_n))$,  of real dimension $4g+2n-2$ (see \cite{kz}):
\[
           \dim(\mathcal{M}^{tr}_g)= 8g-6   \text{ \ and \ }\dim( \mathcal{M}	(\mathcal{H}(k_1 ,\ldots, k_n)))= 4g+2n-2.
\]
We note that the stratum $\mathcal{H}(1,1 ,\ldots, 1)$ is the largest and the only one with full dimension, while the stratum $\mathcal{H}(2g-2)$ with a single cone point is the smallest. These two strata are the main focus of the estimates developed in our article. 

A translation surface $S$ carries a natural conformal structure in which it is a Riemann surface in the sense of conformal analysis or algebraic curve theory (for which we take \cite{fk} as a background). If $S\in\mathcal H(k_1,\ldots,k_n)$, its flat metric is induced by a holomorphic 1-form $h$, whose zeros are precisely the cone points of orders $k_1,\ldots,k_n$. On a fixed Riemann surface, $h$ is uniquely determined up to a nonzero complex factor by its zero divisor. Its real part $\omega$ is a real harmonic 1-form, and $h=\omega+i\star \omega$, where $\star$ denotes the Hodge star operator. Conversely, any nonzero real harmonic 1-form $\omega$ determines a holomorphic 1-form in this way, whose induced flat metric $ds^2=|h|^2$ has cone angles $2\pi(k_i+1)$ at its zeros of orders $k_i$.

\bigskip

The set $\boldsymbol{H}^1(S,\R)$ of all real harmonic 1-forms on $S$ is a real vector space of dimension $2g$. Together with the inner product
\begin{equation*}
\sigma, \tau \mapsto \iint_S \sigma \wedge \star \tau, \qquad \sigma, \tau \in \boldsymbol{H}^1(S,\R)
\end{equation*}
($\wedge$ is the wedge product) it becomes a Euclidean space. In $\boldsymbol{H}^1(S,\R)$ sits the submodule $\boldsymbol{\Lambda}(S)$ consisting of the harmonic 1-forms with integer periods, i.e.\ those for which the integrals over closed curves on $S$ take integer values. $\boldsymbol{\Lambda}(S)$ is a lattice of rank $2g$ and is called \emph{the Jacobian lattice of $S$}. Taking any basis $\sigma_1, \dots, \sigma_{2g}$ of $\boldsymbol{\Lambda}(S)$ and building the so-called \emph{period Gram matrix}
\begin{equation*}
\Gamma = \left( \iint_S \sigma_i \wedge \star \sigma_j\right)_{i,j = 1,\dots,2g}
\end{equation*}
$\boldsymbol{\Lambda}(S)$ becomes the same as the integer lattice $\Z^{2g}$ equipped with the inner product
\begin{equation*}
\mathbf{v}, \mathbf{w} \mapsto \mathbf{v}^t \Gamma \mathbf{w}, \quad \mathbf{v}, \mathbf{w} \in \Z^{2g}.
\end{equation*}
When the lattice aspect does not come into play, $\boldsymbol{\Lambda}(S)$ is identified with the $\Z$-module $H^1(S,\Z)$ of cohomology classes of closed real differential 1-forms on $S$ with integer periods, given that each such class contains a unique harmonic form. $H^1(S,\Z)$ is the dual of the rank $2g$ module  $H_1(S,\Z)$ spanned by the homology classes of closed curves on $S$.

\bigskip

In this article we show that, as in the hyperbolic case, estimates for the energies of harmonic forms on translation surfaces can be obtained from capacity estimates for suitable ring domains around non-separating simple closed geodesics. Generally, for a ring domain $C$ with boundary components $\partial_0 C$, $\partial_1C$ on a Riemann surface the \emph{conformal capacity} is the minimum
\begin{equation}%
\capa(C) = \min \{ \iint_C  \| \nabla f \|^2 \mid  f \mid_{\partial_0C}=0, \,  f\mid_{\partial_1C}=1\},
\label{eq:capa_intro}
\end{equation}
where $f$ varies over all piecewise smooth (or less regular admissible) functions satisfying the given boundary conditions. $\nabla f$ is the gradient. The minimum is achieved by a unique harmonic function. The capacity is invariant under conformal mappings. In Section \ref{sec:cap} we take as ring domains the classical distance collars  $C_w(\gamma)$ and half collars $C^{\pm}_w(\gamma)$ around simple closed geodesics. On translation surfaces their capacities are strongly influenced by the number and the distribution of the singular points that lie within them.

For example, we obtain the following bounds using a detailed analysis of the geometry of collars in Section \ref{sec:geomhalfcollar},

\begin{thm} Let $C^{+}_w(\gamma)$ be a half-collar of width $w$ around a simple closed geodesic $\gamma$ in $S$  and let $\Theta$ be the sum of all essential cone angles in $C^{+}_w(\gamma)$. Then
\begin{equation*}
\frac{\ell(\gamma)}{w} \leq \capa(C^{+}_w(\gamma)) \leq \frac{\Theta}{\log(1+\frac{w\Theta}{\ell(\gamma)})} \leq \frac{\ell(\gamma)}{w} + \frac{\Theta}{2}.
\end{equation*}
\label{thm:mixed_simple_intro}
\end{thm} 
And for two-sided collars,
\begin{thm} Let $C_w(\gamma)$ be a collar of one-sided width $w$ around a simple closed geodesic $\gamma$ in $S$  and let $\Theta$ be the sum of all essential cone angles in $C_w(\gamma)$
\begin{equation*}
\frac{\ell(\gamma)}{2w} \leq \capa(C_w(\gamma)) \leq \frac{\area(C_w(\gamma))}{4w^2} \leq  \frac{\ell(\gamma)}{2w} + \frac{\Theta}{8}.
\end{equation*}
\label{thm:two-sided_intro}
\end{thm} 
A refinement of the theorem is proved in Theorem \ref{thm:two-sided}.

\bigskip 
By definition, the \emph{energy} of a 1-form $\psi$ on $S$ is the integral 
\[
        E( \psi) = E_S(\psi) = \iint_S \psi \wedge \star \psi.
\]
A classical result in Riemann surface theory (e.g. \cite[Chapter II.4]{fk}) is that $\psi$ has minimal energy among all members in its cohomology class if and only if $\psi$ is harmonic. We can thus apply capacity estimates of collars around geodesics to the Jacobian lattice of a Riemann surface by applying them to the harmonic forms that are dual to the geodesics in the following sense:
\begin{defi}[Dual harmonic collar forms] 
Let $\gamma$ be a homologically non trivial simple closed oriented geodesic on $S$. Take any collar $C = C(\gamma)$ around $\gamma$ with boundary component $\partial_0C$ on the right hand side of $\gamma$ and $\partial_1C$ on the left hand side. Then take a smooth test function $f$ on $C$ satisfying $f=0$ in an open neighborhood
of $\partial_0C$ and $f=1$ in an open neighborhood of $\partial_1C$. Its differential $df$ extends to a smooth closed 1-form on $S$ by letting it be equal to 0 outside $C$. The unique harmonic form in the cohomology class thus defined is called the \emph{dual harmonic collar form} of $\gamma$. We denote it by $\duc{\gamma}$. 
\label{def:dualcofo_intro} 
\end{defi} 

An alternative way to define $\duc{\gamma}$ is to extend $\gamma$ to a canonical homology basis $\gamma_1 = \gamma, \delta_1, \gamma_2, \delta_2,$ $\dots, \gamma_g, \delta_g$ with \emph{intersection numbers}  $\inter(\gamma_i,\delta_i) = -\inter(\delta_i,\gamma_i) =1$ and all other intersection numbers equal to $0$. The form $\duc{\gamma}$ is then characterized as the member of the dual cohomology basis that has period 1 over $\delta_1$ and periods 0 over the remaining members of the homology basis.

\bigskip

By attenuating the test functions $f$ in \eqref{eq:capa_intro} arbitrarily little so that they match the boundary conditions for the test functions in Definition \ref{def:dualcofo_intro} and noting that $\Vert \nabla f \Vert^2 = \Vert df \Vert^2 = df \wedge \star df$ we thus have, for any ring domain $C(\gamma)$ around a homologically non-trivial closed geodesic $\gamma$ and the associated harmonic collar form $\duc{\gamma}$:
\begin{equation}
\capa(C(\gamma)) \geq E(\duc{\gamma}).
\label{eq:capdualcofo}
\end{equation}
To get useful results out of this we need two more ingredients. First, an upper bound on the lengths of curves in a homology basis. These are provided in \cite{bdmm1}, Theorem 1.2 and \cite{bdmm2}, Theorem 1.1. Second, we have to make sure that these curves have collars of a certain width. By the infinite negative curvature at the cone points there is no general collar lemma at hand for this as in the case of hyperbolic surfaces. However, we shall prove a collar lemma for \emph{straight} geodesics, i.e., geodesics that do not admit shortcuts. We recall the definition:
\begin{defi}[Straight curves] Let $S$ be a translation surface. We call a simple closed geodesic $\gamma \subset S$ \emph{straight} if for any pair of distinct points $q_1, q_2 \in \gamma$ the global distance $\dist(q_1,q_2)$ on $S$ equals the length $d_\gamma(q_1,q_2)$ of the shorter arc on $\gamma$ between these points.\label{def:straight_intro} 
\end{defi} 
\textbf{Note:} Here we ask that any other geodesic arc $\delta$ between two points $q_1$ and $q_2$ on $\gamma$ that does not lie on $\gamma$ has length $\ell(\delta) \geq d_\gamma(q_1,q_2)$, the length of the shorter of the two complementary arcs of $\gamma$. In most definitions the inequality for $\ell(\delta)$ is strict. However, in the setting of translation surfaces we need greater or equal. \\

For straight curves we prove in Section \ref{sec:shortcurvcoll} (see also \cite{ch}):
\begin{lem}[Collar lemma for straight curves] Let $\sy(S)$ be the length of a shortest simple closed geodesic in $S$. Let $\alpha$ be a straight geodesic on $S$ and let $\omega_{\alpha}$ be the supremum of all $w$ for which $C_w(\alpha)$ is homeomorphic to $\Sh^1\times(-1,1)$. Then
\begin{equation}
\omega_{\alpha} \geq \frac{\sy(S)}{4}.
\end{equation}
\label{lem:cyl_sys_intro}
\end{lem}
Our results treat the two extremal cases, the stratum $\mathcal{H}(1,1,\ldots,1)$ with $2g-2$ cone points and the stratum $\mathcal{H}(2g-2)$ with one cone point. 

\bigskip

In the four theorems that follow we have the following common assumptions: $S$ is a translation surface of genus $g \geq 2$, $\sdl(S)$ the length of its shortest saddle connection, $\sy(S)$ the systole of $S$ and $\alpha \in H_1(S,\Z)$ a non-separating simple \emph{straight} closed geodesic on $S$ with associated harmonic collar form $\duc{\alpha} \in H^1(S,\Z)$. This form is at the same time a member of the Jacobian lattice $\boldsymbol{\Lambda}(S)$ and there seen as a ``lattice vector''. To mark the different points of view we shall use the two notations $\duc{\alpha}=\mathbf{v}_{\alpha}$.
\begin{thm}[Collar forms in $\mathcal{H}(1,1,\ldots,1)$] Assume $S$ lies in the stratum $\mathcal{H}(1,1,\ldots,1)$. Then the vector $\mathbf{v}_\alpha \in \boldsymbol{\Lambda}(S)$ associated to $\alpha$ has squared length
\[
    \| \mathbf{v}_\alpha \|^2 =  E(\duc{\alpha}) <  \frac{ 3.6}{\sdl(S)} \cdot \ell(\alpha).
\]
\label{thm:Jac_energy_intro}
\end{thm} 
In combination with the length estimates from \cite{bdmm1}, Theorem 1.2 this yields 
\begin{thm}[Jacobian lattice in $\mathcal{H}(1,1,\ldots,1)$] Assume $S \in \mathcal{H}(1,1,\ldots,1)$ and let it be scaled such that $\area(S) = 4\pi g$. Then:
\begin{itemize} 
\item[i)] The shortest non-zero vector $\mathbf{v}_1$ in  $\boldsymbol{\Lambda}(S)$ has squared length 
\[
\|\mathbf{v}_1\|^2 \leq \frac{252}{\sdl(S)} \cdot \log(g+1). 
\]
\item[ii)] There exists a sublattice basis $\mathcal{B} = (\mathbf{v}_k)_{k=1,\ldots, 2g}$ of $\boldsymbol{\Lambda}(S)$ in which the first $g$ vectors have squared lengths
\begin{equation*}
\|\mathbf{v}_k \|^2 \leq \frac{252g}{(g-k+1)\sdl(S)} \cdot \log(g-k+2), \qquad k=1,\ldots,g.
\end{equation*} 
\end{itemize}
\label{thm:Jac_lengths_intro}
\end{thm}
The influence of $\sdl(S)$ will be discussed in Section \ref{sec:Depsaddle}. In the stratum $\mathcal{H}(2g-2)$ the two theorems assume the following form in which the cone angle plays a dominant role.

\begin{thm}[Collar forms in $\mathcal{H}(2g-2)$] Assume $S \in \mathcal{H}(2g-2)$, with unique cone point $p$. Let $C_w(\alpha)$ be a collar of width $w\geq\sy(S)/4$, and let $\Theta=4\pi(g-1)$ be the essential cone angle at $p$. Then 
\begin{equation*}
    \| \mathbf{v}_\alpha \|^2 =  E(\duc{\alpha}) \leq  \frac{\ell(\alpha)}{2w} + \frac{3}{4} \log\left(\Theta\right) + \frac{1}{2} < \frac{2 \ell(\alpha)}{\sy(S)}  + \frac{3}{4} \log(g) + \frac{5}{2}.
\end{equation*} 
\label{thm:Jac_energy_H2g-2_intro}
\end{thm} 
\begin{thm}[Jacobian lattice in $\mathcal{H}(2g-2)$] Assume $S \in \mathcal{H}(2g-2)$ and let it be scaled such that $\area(S) = 4\pi g$. Then:
\begin{itemize}

\item[i)] The shortest non-zero vector $\mathbf{v}_1$ in  $\boldsymbol{\Lambda}(S)$ has squared length 
\begin{equation*}
    \| \mathbf{v}_1 \|^2   <  \frac{3}{4} \log(g) + \frac{9}{2}.
\end{equation*}
\item[ii)] There exists a sublattice basis $\mathcal{B} = (\mathbf{v}_k)_{k=1,\ldots, 2g}$ of $\boldsymbol{\Lambda}(S)$ such that the first $g$ vectors have squared lengths
\begin{equation*}
\|\mathbf{v}_k \|^2 \leq \frac{8}{\sy(S)} \cdot \sqrt{\frac{g}{g-k+1}} + \frac{3}{4} \log(g) + \frac{5}{2}, \qquad k=1,\ldots,g. 
\end{equation*} 
\end{itemize}
\label{thm:Jac_H(2g-2)_intro}
\end{thm}

The article is structured as follows. In Section 2 we first illustrate our methods with an example in the stratum $\mathcal{H}(2)$ and enhance the above definitions. In Section 3 we establish the upper bounds on the energies of dual collar forms. In Section 4 we gather the results about the lengths of curves and show that curves with certain minimality properties always have collars of a certain width. In Sections 5 and 6 we then apply our findings to prove Theorems \ref{thm:Jac_energy_intro}- \ref{thm:Jac_H(2g-2)_intro}. Finally, in the Appendix we show how to find the test function used in Section 6 by solving explicitly a Dirichlet boundary problem with non-linear boundary data.   

\section{Homology and cohomology bases on an example in $\mathcal{H}(2)$}

We interpret the preceding concepts on the well-studied $L$-shape surface where the Jacobian lattice is known explicitly (e.g.\ \cite{cfm}, \cite{ro}, \cite{sl}, \cite{sh}) and compare the estimates resulting from the collar method with the exact values. Since this paragraph is meant to serve as an illustration we proceed ``by hand'' without using the general facts that will be proved later. 

\bigskip

\begin{figure}[b!]
 \begin{center}
 \leavevmode
\SetLabels
\L(.35*.70) $S_L$\\
\L(.135*.60) $R_1$\\
\L(.135*.275) $R_2$\\
\L(.30*.275) $R_3$\\
\L(.003*.50) $\,\,p$\\
\L(.00*.80) $\alpha_1$\\
\L(.108*.728) $\alpha_2$\\
\L(.09*.935) $\,\beta_1$\\
\L(.365*.32) $\,\alpha_4$\\
\L(.35*.52) $\,\alpha_3$\\
\L(.48*.335) $\beta_2$\\
\L(1.01*.47) $0 / 6\pi$\\
\L(.65*.11) $4\pi$\\
\L(.65*.83) $2\pi$\\
\L(.62*.58) $\,\alpha_1$\\
\L(.875*.705) $\alpha_3$\\
\L(.82*.22) $\beta_1$\\
\L(.915*.565) $\beta_2$\\
\endSetLabels
\AffixLabels{%
\includegraphics[height=6.5cm]{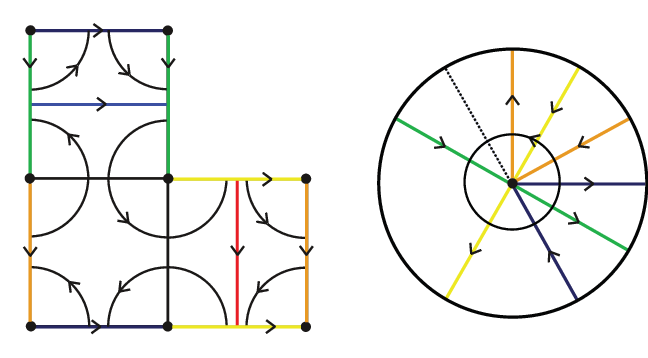}}
\end{center}
\caption{The surface $S_L$ consisting of $3$ unit squares, with the homology basis $\mathcal{A} = (\alpha_1,\alpha_2,\alpha_3,\alpha_4)$ and the auxiliary curves $\beta_1$ and $\beta_2$. A topological disk around the cone point $p$ with cone angle $6\pi$ is shown schematically on the right.}
\label{fig:Lshape1}
\end{figure}

Consider the L-shape $L$ in the Euclidean plane composed of the unit squares $R_1$, $R_2$ and $R_3$ as shown in \textit{Figure \ref{fig:Lshape1}}. We paste together opposite sides (left-right and top-bottom) to obtain a translation surface $S_L$ with a single cone point $p$ of cone angle of $6\pi$. By the Euler characteristic (see \eqref{eq:Euler}) $S_L$ has genus $2$. It lies in the stratum $\mathcal{H}(2)$. 

The first step is to introduce a short basis for the homology $H_1(S_L,\Z)$. Let $\alpha_1, \dots, \alpha_4, \beta_1, \beta_2$ be the closed geodesics on $S_L$ defined by the six straight line segments of length 1 in $L$ as drawn on the left hand side in \textit{Figure} \ref{fig:Lshape1}, marked with these letters respectively and directed by the arrows. Among them, $\alpha_1, \alpha_3, \beta_1, \beta_2$ are saddle connections and $\alpha_2, \alpha_4$ are ``ordinary'' closed geodesics. Note that $\alpha_2$ is homotopic to $\beta_1$ and $\alpha_4$ homotopic to $\beta_2$. Since $S_L$ is made up of squares of side length 1, no non-contractible closed curve on $S_L$ can have length < 1. Hence, all six geodesics are systoles.

%

%

The intersection numbers of the geodesics that pass through $p$ are easier to see in the picture on the right of \textit{Figure \ref{fig:Lshape1}} showing, schematically, the disk neighborhood of cone angle $6\pi$ which on the left is split into the 12 right angled circle sectors. For the intersection matrix $I$ of the $\alpha$- curves we have

\begin{eqnarray*}
I = \left(\inter(\alpha_i,\alpha_j \right))_{i,j=1,\ldots,4} = 
\begin{pmatrix}  
0 & 1 & -1 & 0 \\
-1 & 0 & 0 & 0 \\
1 & 0 & 0 & -1 \\
0 & 0 & 1 & 0 \\
\end{pmatrix},  \quad  \det(I) = 1.  
\end{eqnarray*}
It follows that $\mathcal{A} = (\alpha_1,\alpha_2,\alpha_3,\alpha_4)$ is a homology basis for $H_1(S_L,\Z)$ where, as usual, we identify closed geodesics with their homology classes.

\subsection{A dual collar basis for the cohomology} \label{sec:dual_basis}

\begin{figure}[b!]
\SetLabels
\L(.37*.72) $S$\\
\L(.19*.55) $R_1$\\
\L(.21*.18) $R_2$\\
\L(.41*.23) $R_3$\\
\L(.09*.50) $\,\,p$\\
\L(.09*.79) $\alpha_1$\\
\L(.17*.755) $\alpha_2$\\
\L(.16*.99) $\beta_1$\\
\L(.38*.30) $\alpha_4$\\
\L(.34*.53) $\,\alpha_3$\\
\L(.34*-.02) $\,\alpha_3$\\
\L(.47*.30) $\beta_2$\\
\L(.159*.89) $C_1$\\
\L(.310*.38) $C_1$\\
\L(.205*.84) $C_2$\\
\L(.79*.72) $S$\\
\L(.51*.50) $\,\,p$\\
\L(.58*.76) $\alpha_2$\\
\L(.80*.32) $\,\alpha_4$\\
\L(.62*.40) $\,\,\gamma_1$\\
\L(.67*.29) $\,\gamma_3$\\
\endSetLabels
\AffixLabels{%
\centerline{%
\includegraphics[height=6cm,width=12.5cm]{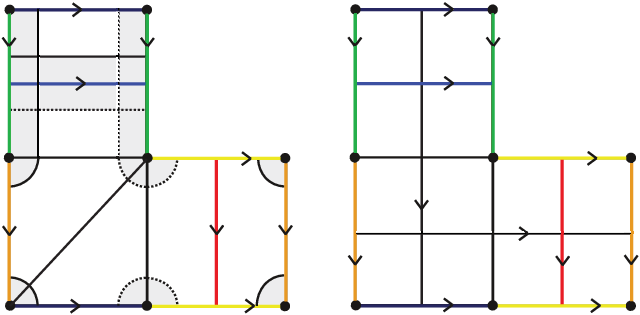}}}
\caption{Left: The surface $S$ with the homology basis $\mathcal{A} = (\alpha_1,\alpha_2,\alpha_3,\alpha_4)$ and a collar $C_1$ around $\alpha_1$ and $C_2$ around $\alpha_2$. Right: The alternative homology basis $\mathcal{B} = (\gamma_1,\alpha_2,\gamma_3,\alpha_4)$.}
\label{fig:Lshape2}
\end{figure}

Next we introduce the associated collar forms as in Definition \ref{def:dualcofo_intro} for which we then estimate the energies. For the collar around $\alpha_i$ we take the set of points $q$ such that 
\begin{equation}
\dist(q,\alpha_i) < b \leq \frac{1}{2}
\label{eq:dist_b}
\end{equation}
for a suitable $b$ and let $\partial_0 C_i$ be its boundary component on the right-hand side of the oriented curve $\alpha_i$ and $\partial_1 C_i$ the boundary component on the left-hand side. The collars $C_1$ around $\alpha_1$ and $C_2$ around $\alpha_2$ are depicted in \textit{Figure \ref{fig:Lshape2}} on the left for $b$ slightly less than $\frac{1}{4}$. In the figure, $C_1$ is split into two rectangles of area $b$ and eight circle sectors of area $\frac{\pi}{4}b^2$. The collar around $\alpha_2$ appears on $L$ as a rectangle of area $2b$.

By symmetry the collars $C_3$ around $\alpha_3$ and $C_4$ around $\alpha_4$ can be obtained by mirroring $C_1$, $C_2$ along the diagonal of $R_2$.

As test function on $C_i$ we take the function $f_i$ that is $0$ on $\partial_0 C_i$ and increases linearly with the distance from $\partial_0 C_i$ to $1$ on $\partial_1 C_i$. In terms of the two half collars $C_i^{-}$, $C_i^{+}$ on the right and left sides of $C_i$ it can be written as
\begin{equation*}
f_i(q) = \frac{1}{2b}
\begin{cases}
b - \dist(q,\alpha_i), \quad q \in C_i^{-}
\\
b + \dist(q,\alpha_i), \quad q \in C_i^{+} \ .
\end{cases}
\end{equation*}
Generally, distance functions to a subset have gradient of length 1 and so
\begin{equation}
\Vert \nabla f_i \Vert = \Vert df_i \Vert = \frac{1}{2b} \quad \text{on $C_i$.}
\label{eq:nablafi}
\end{equation}
Since $f_i$ is constant along the boundary $\partial C_i$ of $C_i$ it defines a unique cohomology class $[f_i] \in H^1(S_L,\Z)$ with the property that for every $\epsilon > 0$ and $\delta >0$ there exists a smooth 1-form $s_i \in [f_i]$ that coincides with $df_i$ on $\{ q \in C_i \mid \dist(q, \partial C_i) > \delta \}$, is the zero 1-form on $S_L \setminus C_i$ and has norm $\Vert s_i \Vert < \frac{1}{2b} + \epsilon$ on the boundary neighborhood $\{q \in C_i \mid \dist(q,\partial C_i) < \delta \}$.

We let $\sigma_i$ be the unique harmonic form and at the same time unique energy minimizer in the class $[f_i]$. By \eqref{eq:nablafi} its energy has the upper bound
\begin{equation}
E(\sigma_i) = \iint_{S_L} \Vert \sigma_i \Vert^2 \leq \iint_{C_i} \Vert df_i \Vert^2 = \frac{1}{4b^2}\area(C_i), \qquad (i=1, \dots, 4).
\label{eq:Esigmai1}
\end{equation}
For the largest possible value $b = \frac{1}{2}$ these bounds become
\begin{equation}
\area(C_1) =  \area(C_3) = 1 + \frac{\pi}{2} \simeq 2.57, \quad \area(C_2) = \area(C_4) = 1.
\label{eq:Esigmai2}
\end{equation}
For $i=1, \dots, 4$, the $\sigma_i$ are exactly the \emph{dual collar forms} $\duc{\alpha_i}$ of  the geodesics $\alpha_i$ in the sense of Definition \ref{def:dualcofo_intro}. In the next subsection (or more generally in Lemma \ref{L:dualcollarbasis}) we show that they form a basis for $H^1(S_L,\Z)$. 

\bigskip 
We can also get lower bounds for the energies by looking at cylinders using the following: For any cylinder or ring domain $C$ there are the two reciprocal conformal invariants 
\begin{equation}
\modl(C) = \frac{1}{\capa(C)}
\label{eq:confmodule}
\end{equation}
where $\modl(C)$, the \emph{modulus of $C$}, is the minimum of the energies of the closed 1-forms on $C$ whose periods over the curves that are homotopic to the boundary curves equal 1. The ring domain is conformally equivalent to a unique Euclidean cylinder $\R/[x \mapsto x +1] \times [0, h_C]$. On this model of $C$ the energy minimizer is the harmonic form $dx$ and we have 
\begin{equation}
\modl(C) = h_C.
\label{eq:euclidcylinder}
\end{equation}
To apply these facts to $\sigma_1$ we let $\tilde{R}_1 \subset S_L$ be the cylinder obtained from the square $R_1$ by identifying its left and right sides with each other. The restriction $\tilde{\sigma}_1$ of $\sigma_1$ to $\tilde{R}_1$ has periods 1 over the closed curves in the homology class of $\alpha_2$ and is therefore an admissible test form for the modulus of $\tilde{R}_1$. Together with \eqref{eq:euclidcylinder} we get
\begin{equation*}
E(\sigma_1) \geq E_{\tilde{R}_1}(\tilde{\sigma}_1) \geq \modl(\tilde{R}_1) = 1.
\end{equation*}
For $\sigma_2$ we proceed similarly, using the cylinder $\tilde{R}_{12} $ obtained from the rectangle $R_1 \cup R_2$ by identifying the top side of $R_1$ with the bottom side of $R_2$. Here it is only the interior of the cylinder that can be looked at as a subset of $S_L$. But still, we have $E(\sigma_2) \geq \modl(\tilde{R}_{12})$. This time we have $\modl(\tilde{R}_{12}) = \frac{1}{2}$ and so $E(\sigma_2) \geq \frac{1}{2}$.

\bigskip

\textbf{Summary:} In total, the collar method yields the following, where we recall that $\sigma_i = \duc{\alpha}_i$ ($i=1,\dots,4$):
\begin{equation}
1 \leq E(\duc{\alpha}_1) = E(\duc{\alpha}_3) \leq 1+\frac{\pi}{2} \text{ \ \ and \ \ } \frac{1}{2} \leq E(\duc{\alpha}_2) = E(\duc{\alpha}_4) \leq 1.
 \label{eq:summary1}
\end{equation}
We shall compare these values with the exact ones in Subsection \ref{sec:numexact}.

\subsection{Alternative basis for the homology}\label{sec:alternative}

We apply the method to an alternative, slightly less ``short'' homology basis and, in addition, check that the above forms $\sigma_1, \dots, \sigma_4$ form a basis for $H^1(S_L,\Z)$. 

For this verification we introduce, as an auxiliary tool, the canonical homology basis
\[
      \mathcal{C} = (c_1,c_2,c_3,c_4) :=  (\alpha_1,\alpha_2,\alpha_4,\gamma_3).
\]
(see \textit{Figure} \ref{fig:Lshape2})
Denote by $\ph_j$ the canonical dual harmonic forms defined by $\int_{c_i}\ph_j = \delta_{ij}$ (Kronecker delta) for $i,j = 1,\dots,4$. For canonical bases the dual collar forms are $\duc{c}_1=\ph_2$, $\duc{c}_2=-\ph_1$, $\duc{c}_3=\ph_4$, $\duc{c}_4=-\ph_3$. Therefore,
\begin{equation*}
(\ph_1,\ph_2,\ph_3,\ph_4) = (-\duc{\alpha}_2,\duc{\alpha}_1,-\duc{\gamma}_3,\duc{\alpha}_4).
\end{equation*}
Furthermore, $\duc{\gamma}_3$ has the same integrals over the cycles $c_i$ as the sum $\duc{\alpha}_2+\duc{\alpha}_3$, as can be seen in \textit{Figure} \ref{fig:Lshape2} by representing the cohomology classes of $\duc{\gamma}_3$, $\duc{\alpha}_2$, $\duc{\alpha}_3$ by forms that are 0 outside thin collars around $\gamma_3$, $\alpha_2$, $\alpha_3$. Therefore, $\duc{\gamma}_3 = \duc{\alpha}_2 + \duc{\alpha}_3$ and so
\begin{equation*}
(\ph_1,\ph_2,\ph_3,\ph_4) = (-\duc{\alpha}_2,\duc{\alpha}_1,-(\duc{\alpha}_2 + \duc{\alpha}_3),\duc{\alpha}_4).
\end{equation*}
This shows that $(\duc{\alpha}_1, \dots, \duc{\alpha}_4)$ and hence $(\sigma_1, \dots,\sigma_4)$ form a basis.

As a second example consider the homology basis for $H_1(S_L,\Z)$.
\begin{equation*}
\mathcal{B} = (b_1,b_2,b_3,b_4) := (\gamma_1, \alpha_2, \gamma_3, \alpha_4)
\end{equation*}
with intersection matrix

\begin{eqnarray*}
\tilde{I} = \left(\inter(b_i,b_j \right))_{i,j=1,\ldots,4} = 
\begin{pmatrix}  
0 & 1 & 1 & 0 \\
-1 & 0 & 0 & 0 \\
-1 & 0 & 0 & -1 \\
0 & 0 & 1 & 0 \\
\end{pmatrix},  \text{ \ where \ } \det(\tilde{I}) = 1.  
\end{eqnarray*}
In the same way as $\duc{\gamma}_3 = \duc{\alpha}_2 + \duc{\alpha}_3$ we have, by mirror symmetry, that $\duc{\gamma}_1 = \duc{\alpha}_1 + \duc{\alpha}_4$. This yields $(\duc{b}_1,\duc{b}_2,\duc{b}_3,\duc{b}_4) = (\duc{\alpha}_1+\duc{\alpha}_4,\duc{\alpha}_2,\duc{\alpha}_2+\duc{\alpha}_3,\duc{\alpha}_4)$ and in turn,
\begin{equation*}
(\duc{\alpha}_1,\duc{\alpha}_2,\duc{\alpha_3},\duc{\alpha_4}) = (\duc{b}_1-\duc{b}_4, \duc{b}_2, \duc{b}_3-\duc{b}_2,\duc{b}_4),
\end{equation*}
from which follows that the $\duc{b}_i$ form a basis. To estimate the energy $E(\duc{\gamma}_1) = E(\duc{\gamma}_3)$ we use for the upper bound the collar $\tilde{C}_1 = \left\{q \in S_L \mid \dist(q,\gamma) < \frac{1}{2} \right \}$ to get $E(\duc{\gamma}_1) \leq \capa(\tilde{C}_1) =2$.

For the lower bound we use \emph{two} cylinders: $C_1'$ obtained from $R_1$ by identifying its left and right sides, and $C_1''$ obtained from the rectangle $R_2 \cup R_3$ by identifying its left and right sides. The interiors of the two are naturally identified with disjoint subsets of $S_L$. The integral of $\Vert \duc{\gamma}_1 \Vert^2$ over either cylinder is bounded from below by its conformal modulus. Consequently,
\begin{equation*}
E(\duc{\gamma}_1) =E(\duc{\gamma}_3) \geq \modl(C_1') + \modl(C_1'') = 1 + \frac{1}{2}.
\end{equation*}

\textbf{Summary:} For $\mathcal{B}$ the collar method yields
\begin{equation}
\frac{1}{2} \leq E(\duc{\alpha}_2) = E(\duc{\alpha}_4) \leq 1 \text{ \ \ and \ \ } \frac{3}{2} \leq E(\duc{\gamma}_1) = E(\duc{\gamma}_3) \leq 2.
 \label{eq:summary2}
\end{equation}
\begin{rem}
We note that the estimates obtained from the alternative homology basis can be easily generalized to staircase surfaces made from rectangles or parallelograms. However, in this case the period matrices can be calculated exactly (see \cite{sh}). Furthermore an open question is whether to improve the energy estimates for elements of the cohomology one would have to improve the estimates on the disks (for which we attempt an approach in the Appendix) or avoid geodesics with cone points as in the case of the alternative basis. 
\end{rem}

\subsection{Exact and numerical values}\label{sec:numexact}
In this section we compare the energy estimates obtained by the methods of this paper with some true values by looking at the period matrix
\begin{equation*}
\Gamma = \left( \iint_S \sigma_i \wedge \star \sigma_j\right)_{i,j = 1,\dots,4}
\end{equation*}
with respect to the symplectic canonical homology basis
\begin{equation*}
\{a_1, a_2, a_3, a_4\} = \{\gamma_3, -\alpha_3, -\gamma_1, -\alpha_1\}
\end{equation*}
and its dual basis of harmonic 1-forms defined by $\int_{a_i}\sigma_j = \delta_{ij}$
\begin{equation*}
\{\sigma_1, \sigma_2, \sigma_3, \sigma_4\} = \{\ -\duc{a}_3, -\duc{a}_4, \duc{a}_1, \duc{a}_2  \} = \{ \duc{\gamma}_1, \duc{\alpha}_1, \duc{\gamma}_3, -\duc{\alpha}_3 \}.
\end{equation*}
(These $\sigma_i$ are not the same as in Section \ref{sec:dual_basis}).

\begin{figure}[b!]
\SetLabels
\endSetLabels
\AffixLabels{%
\centerline{%
\raisebox{8pt}{\includegraphics[width=7cm]{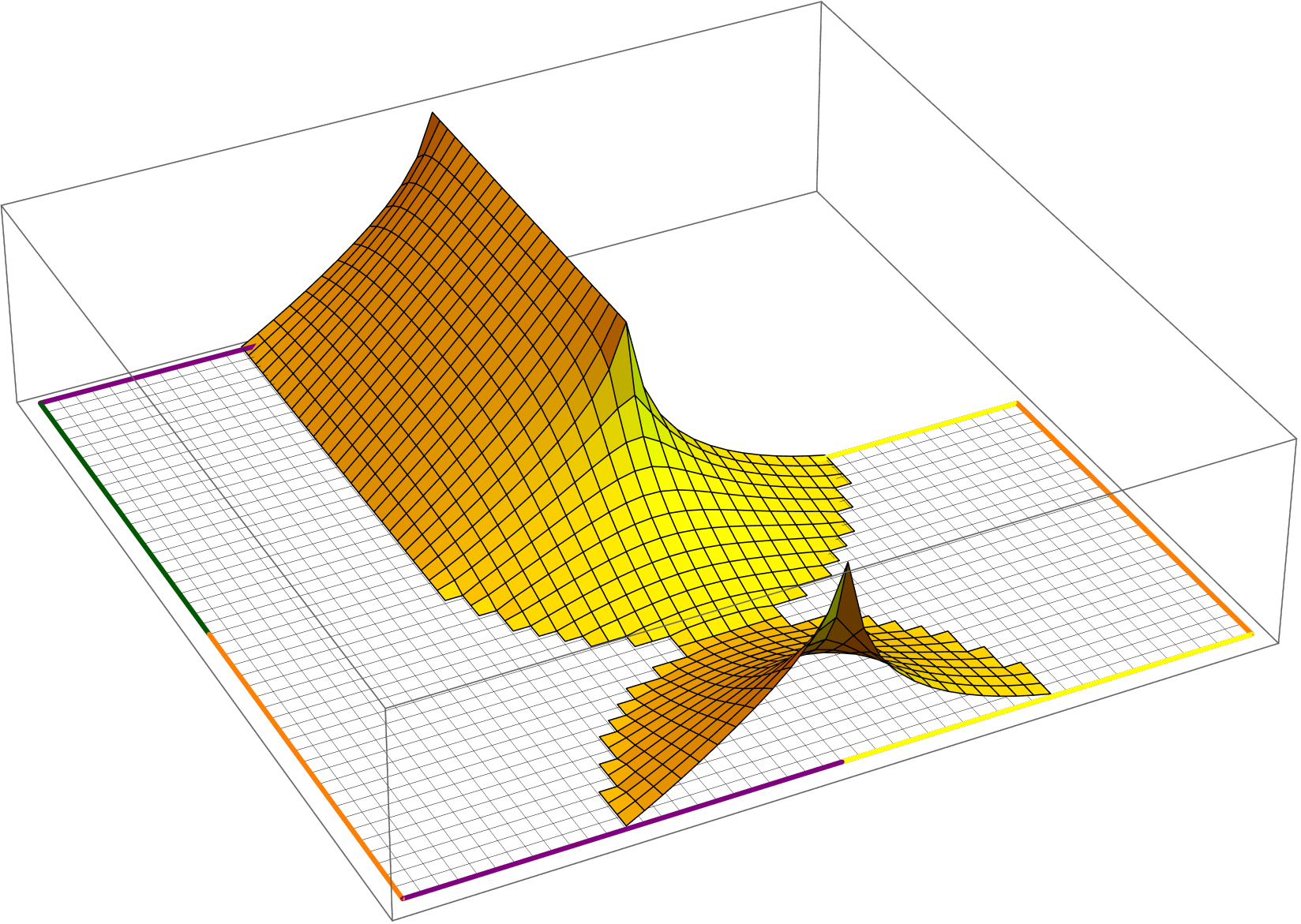}}\rule{20pt}{0pt}\includegraphics[width=6cm]{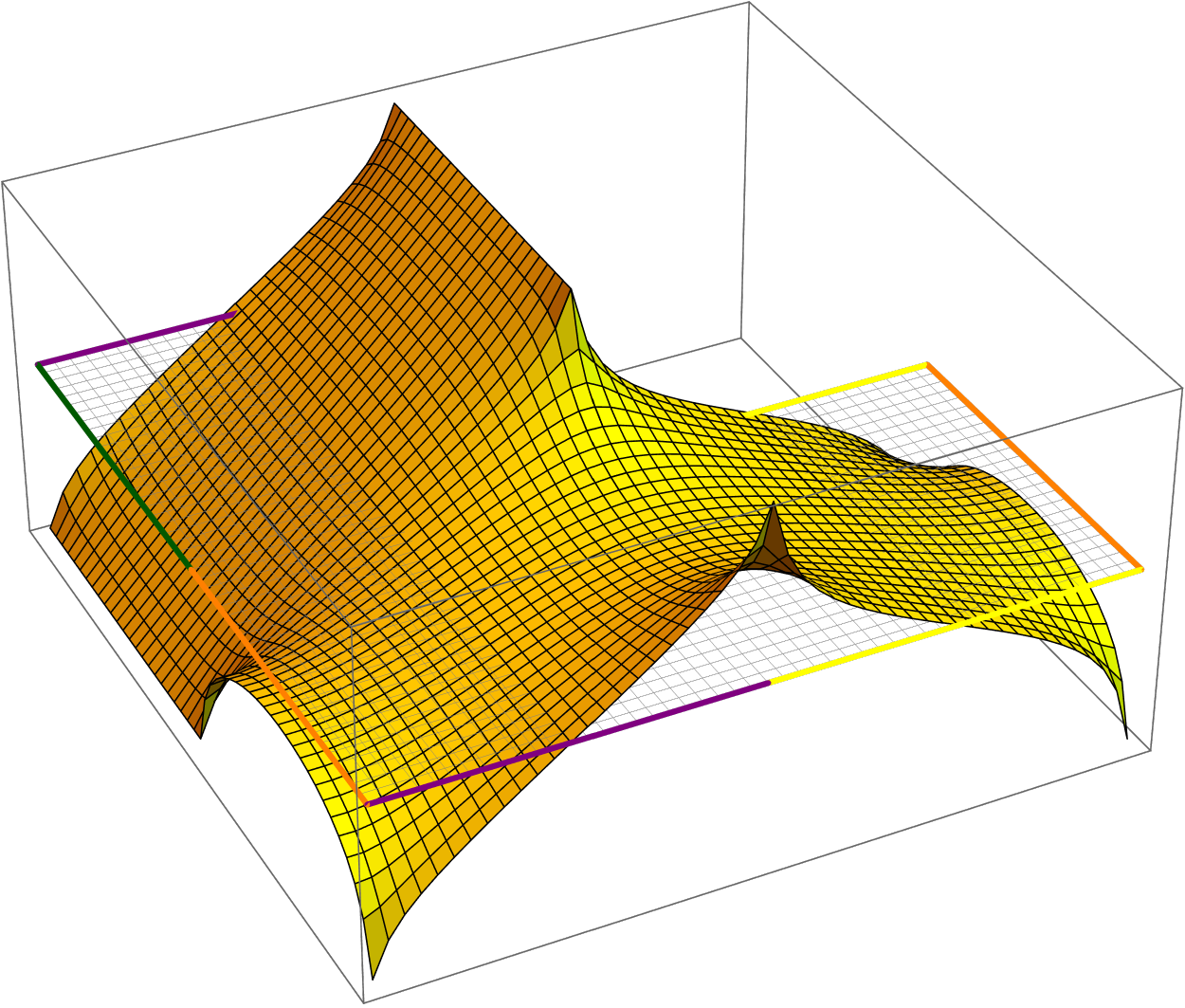}}}
\caption{Left: Harmonic function in $C_{\nicefrac{1}{2}}^{+}(\alpha_1)$ with boundary values 0 and $\nicefrac{1}{2}$. Right: The harmonic function with values in $[\nicefrac{-1}{2},\nicefrac{1}{2}]$ whose differential is $\duc{\alpha}_1$.}
\label{fig:Lshape3}
\end{figure}

In \cite{sl}, Silhol computes period matrices of L-shape translation surfaces for these bases via their conformal equivalence to the algebraic curves $y^2 = x(x^2-1)(x-a)(x-1/a) $, ($x, y \in \C \cup \{\infty\}$, $a$ a real parameter, $a \neq -1,0,1$).
For the latter the period matrix is computable via explicitly known holomorphic differentials and for the L-shape considered in this section the result is (\cite{sl} (3.7) for $\alpha=2$)
\begin{equation}
\Gamma =
\begin{pmatrix}
\nicefrac{5}{3}&\nicefrac{4}{3}&0&0\\
\nicefrac{4}{3}&\nicefrac{5}{3}&0&0\\
0&0&\nicefrac{5}{3}&-\nicefrac{4}{3}\\
0&0&-\nicefrac{4}{3}&\nicefrac{5}{3}
\end{pmatrix} 
\label{eq:GammaZ}
\end{equation}
This, and using that $\duc{\alpha}_2 = \sigma_3 + \sigma_4$ yields the following exact values for the collar forms estimated in the summaries \eqref{eq:summary1}, \eqref{eq:summary2},
\begin{equation}
E(\duc{\alpha}_1) = E(\duc{\alpha}_3) = E(\duc{\gamma}_1) = E(\duc{\gamma}_3) = \frac{5}{3},
\quad
E(\duc{\alpha_2})=E(\duc{\alpha_4})=\frac{2}{3}.
\label{eq:exact}
\end{equation}

The rather large discrepancy between the two bounds for $E(\duc{\alpha}_1)$ in \eqref{eq:summary1} stems from the linearity of the chosen test functions in the half collars which does not take advantage of the fact that the capacity of a punctured disk is zero. Figure \ref{fig:Lshape3} on the left shows a numerical approximation of the harmonic function that realizes the capacity. While the linear test function yields the bound $\capa(C_{\nicefrac{1}{2}}^{+}(\alpha_1))\leq 4\area(C_{\nicefrac{1}{2}}^{+}(\alpha_1)) = 2 + \pi$ the numerical approximation yields
\begin{equation}
\capa(C_{\nicefrac{1}{2}}^{+}(\alpha_1)) \approx 3.611
\label{eq:numerical}
\end{equation}
which, by the symmetry between the two half collars around $\alpha_1$, suggests the numerical upper estimate $E(\duc{\alpha}_1) \leq \frac{1}{2} \capa(C_{\nicefrac{1}{2}}^{+}(\alpha_1)) \approx 1.806$ (without a certified numerical error bound) that comes rather close to the exact value in \eqref{eq:exact}. In the figure on the right-hand side we show, for comparison, a numerical approximation of the (up to an additive constant unique) harmonic function whose differential is $\duc{\alpha}_1$. 

For the numerical approximations we used the basic squared grid method for Laplacians; for much more accurate procedures on square tiled translation surfaces we refer the reader to \cite{cfm}.

\section{Capacities of collars on a translation surface}\label{sec:cap}

In this section we develop the capacity estimates of collars around simple closed geodesics. Later these  estimates will give us upper bounds on the energies of elements of the integer cohomology. Throughout this section, $S$ is a given translation surface.

We use the following notations: A \emph{collar} $C_w(\gamma)$ of \emph{width} $w$ around a simple closed geodesic $\gamma$ is a distance neighborhood 
\begin{equation}
C_w(\gamma)=\left\{q \in S \mid \dist(q,\gamma) < w  \right\}
\label{def:cylinder}
\end{equation}
that is homeomorphic to $\Sh^1 \times (-1,1)$. On translation surfaces closed geodesics in homotopy classes of simple closed curves may have double points at cone points. We exclude geodesics of this kind from the simple closed geodesics even though the self intersections are not transversal. Hence, around $\gamma$ there is always a collar of a certain width $w >0$.  

The collar is separated along $\gamma$ into two \emph{half collars} $C_w^{-}(\gamma)$ homeomorphic to $\Sh^1 \times (-1,0]$ and $C_w^{+}(\gamma)$ homeomorphic to $\Sh^1 \times [0,1)$ consisting of the points on the right and left sides of $\gamma$ with respect to some chosen orientation of $\gamma$. We also call $w$ the \emph{width of the half collars} $C_w^{\pm}(\gamma)$. The boundary components of $C_w^{+}(\gamma)$ and $C_w^{-}(\gamma)$ that are different from $\gamma$ are denoted respectively by $\partial_w^{+}(\gamma)$ and $\partial_w^{-}(\gamma)$. We call them the \emph{outer boundaries} of the half collars.
\bigskip


\subsection{The geometry of a half collar and fragmented embeddings}\label{sec:geomhalfcollar}
Let $C_w^{+}(\gamma) \subset S$  be a half collar as above. Denote by $p_{11}, \dots, p_{1m}$ the cone points in $C_w^{+}(\gamma)$ that lie on $\gamma$, enumerated in the direction of $\gamma$ and by $p_2, \dots, p_n$ the cone points of $S$ that lie in $C_w^{+}(\gamma) \setminus \gamma$, enumerated with increasing distances from $\gamma$. For the ease of exposition we assume that both sequences are not void and also that the distances of $p_2, \dots, p_n$ from $\gamma$ are all different. In some places, we will provide hints for the remaining cases.

The following geometric quantities come into play: For the cone points $p_{1j}$ that lie on $\gamma$ we let $\Theta_{1j}$ be the \emph{essential boundary cone angle} of $C_w^{+}(\gamma)$ at $p_{1j}$ i.e.\ $-\pi$ + the measure of the angle of $\gamma$ at $p_{1j}$ that opens into the direction of $C_w^{+}(\gamma)$. We sum them up to
\begin{equation}
\Theta_1 = \Theta_{11} + \dots + \Theta_{1m}.
\label{eq:sumtheta1j}
\end{equation}
(If there are no cone points on $\gamma$ we set $\Theta_1 = 0$.) For the cone points in the interior of $C_w^{+}(\gamma)$ we set
\begin{equation}
\Theta_i = 2 \pi \cdot \text{ord}(p_i), \quad (i=2, \dots, n),
\label{eq:coneangle}
\end{equation}
where $\text{ord}(p_i)$ is the order of the cone point. (If there are no such cone points we set $n=1$.) Observe that the $\Theta_i$ are the essential cone angles from \eqref{eq:essconeangle} and that for each boundary vertex $p_{1j}$ the angle $\Theta_{1j}$ and the corresponding angle $\Theta'_{1j}$ in the half collar $C_w^{-}(\gamma)$ add up to the essential cone angle at $p_{1j}$.

Furthermore, there are the distances to the boundaries,
\begin{equation}
\begin{alignedat}{3}
\delta_1 &= 0, \quad & \delta_{n+1} &= w, \quad & \delta_i &= \dist(p_i, \gamma),
\\
\varrho_1&= w, \quad & \varrho_{n+1} &= 0, \quad  & \varrho_i &= \dist(p_i,\partial_w^{+}(\gamma)),
\end{alignedat}
\quad (i=2, \dots, n).
\label{eq:distances}
\end{equation}
and the differences
\begin{equation}
 b_i = \delta_{i+1}-\delta_i, \quad (i=1, \dots, n).
\label{eq:diffdist}
\end{equation}
(In the case where the sequence $p_2, \dots p_n$ is void we read \eqref{eq:distances}, \eqref{eq:diffdist} with $n = 1$.) We let $\lambda_2, \dots, \lambda_n$ be the parallel lines  (curves of constant distance from $\gamma$) that pass through $p_2, \dots, p_n$ and, for completion, set $\lambda_1 = \gamma$, $\lambda_{n+1}=\partial^{+}_w(\gamma)$. 

These lines separate $C_w^{+}(\gamma)$ into annuli
\begin{equation}
\mathcal{B}_i = \{q \in C_w^{+}(\gamma) \mid \delta_i \leq \dist(q, \gamma) <\delta_{i+1}) \},  \quad  (i=1, \dots, n).
\label{eq:parallelannuli}
\end{equation}
We call them \emph{the parallel strips}. The strips are further decomposed into segments $\mathcal{B}_{ik}$, $k=1, \dots, k_i$ as follows:

\bigskip

\textbf{Segments of} $\mathcal{B}_1$: There are two families: 1°) the circular disk sectors $\mathcal{D}_{1j}$ at the cone points $p_{1j}$ of radius $b_1$ and angle $\Theta_{1j}$, for $j=1, \dots, m$; 2°) the rectangles $\mathcal{R}_j$ of height $b_1$ between them (with $\mathcal{R}_m$  adjacent to $\mathcal{D}_{1m}$ and $\mathcal{D}_{11}$). The disk sectors and rectangles are relabelled uniformly in the direction of $\gamma$ as $\mathcal{B}_{1j}$, $j=1, \dots 2m$.

\begin{figure}[h!]
 \begin{center}
 \leavevmode
\SetLabels
\L(.33*.92) $\mathcal{D}_{11}$\\
\L(.79*.90) $\mathcal{D}_{12}$\\
\L(.06*.152) $\mathcal{R}_{2}$\\
\L(.80*.152) $\mathcal{R}_{2}$\\
\L(.40*.152) $\mathcal{R}_{1}$\\
\L(.135*.25) $u$\\
\L(.186*.25) $u'$\\
\L(.61*.25) $v$\\
\L(.66*.25) $v'$\\
\L(.165*.79) $u$\\
\L(.32*.65) $u'$\\
\L(.64*.75) $v$\\
\L(.77*.675) $v'$\\
\L(.16*-.07) $p_{11}$\\
\L(.63*-.07) $p_{12}$\\
\L(.92*-.07) $\gamma$\\
\L(1.02*.20) $\mathcal{B}_{1}$\\
\endSetLabels
\AffixLabels{%
\includegraphics[height=4cm]{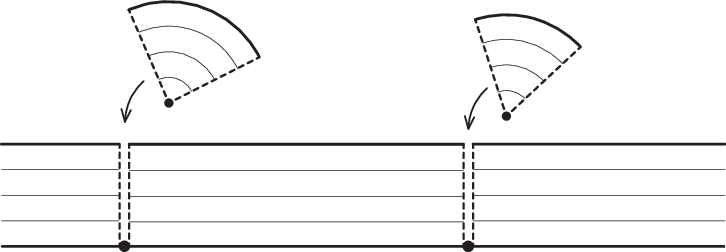}}
\end{center}
\caption{Strip $\mathcal{B}_1$ subdivided into two rectangles and two circle sectors. Dashed lines with the same label are glued together. The thin lines are the parallel lines $\lambda_{[s]}.$}
\label{fig:stripB1}
\end{figure}

The decomposition is illustrated schematically in Figure \ref{fig:stripB1} for $m=2$ showing the rectangles along $\gamma$. The disk sectors $\mathcal{D}_{1j}$ have been drawn separately and must be interpreted as being inserted between the corresponding rectangles via identification of the dashed sides. We recall that the angles $\Theta_{1j}$ are the essential boundary angles at the $p_{1j}$ and may be bigger than $2 \pi$.

\bigskip

\textbf{Segments of} $\mathcal{B}_2$. The sides of the segments $\mathcal{B}_{1j}$ that lie on $\lambda_2$ separate $\lambda_2$ into $2m$ arcs, and the straight lines emanating orthogonally from their endpoints into $\mathcal{B}_2$ separate $\mathcal{B}_2$ into segments $\mathcal{B}'_{2j}$, $j=1,\dots,2m$, each $\mathcal{B}'_{2j}$ having on $\lambda_2$ a side in common  with $\mathcal{B}_{1j}$. 

\begin{figure}[h!]
 \begin{center}
 \leavevmode
\SetLabels
\L(.29*.63) $\mathcal{D}_2$\\
\L(.08*.32) $\mathcal{B}''_{2j_2}$\\
\L(.30*.335) $\mathcal{B}'''_{2j_2}$\\
\L(.28*.06) $\mathcal{B}_{1j_2}$\\
\L(.20*.155) $p_2$\\
\L(.435*.095) $\lambda_2$\\
\L(.465*.38) $\lambda_3$\\
\L(.453*.24) $b_2$\\
\L(.80*-.10) $p$\\
\L(.78*.14) $\mathcal{B}_{p1}^1$\\
\L(.835*.06) $b_i$\\
\L(.86*.175) $\lambda_{i+1}$\\
\L(.912*.375) $\lambda_{i+2}$\\
\L(.96*.575) $\lambda_{i+3}$\\
\L(.94*.93) $\partial_w^{+}(\gamma)$\\
\endSetLabels
\AffixLabels{%
\includegraphics[height=4cm]{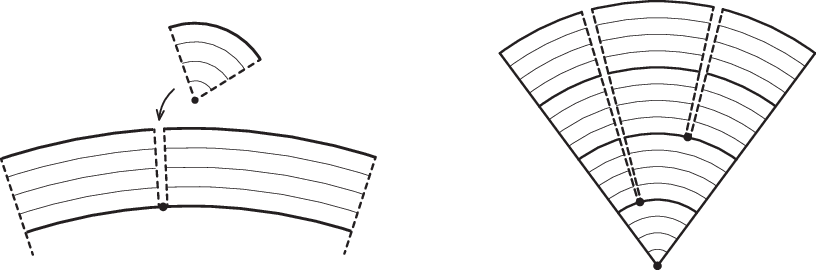}}
\end{center}
\caption{On the left: two ring sectors with a circle sector in between. On the right: descendants of $p$ forming a fragmented embedded disk sector.}
\label{fig:fragmentedSector}
\end{figure}

For one of these segments, say $\mathcal{B}'_{2j_2}$ the side that lies on $\lambda_2$ contains the cone point $p_2$. This segment is separated into three parts: a disk sector $\mathcal{D}_2$ of radius $b_2$ and angle $\Theta_2$ whose sides form right angles with $\lambda_2$ and the remaining parts $\mathcal{B}''_{2j_2}$, $\mathcal{B}'''_{2j_2}$, on either side of $\mathcal{D}_2$. This is illustrated in \textit{Figure} \ref{fig:fragmentedSector} on the left, where again the disk sector is drawn separately and must be interpreted as being glued to $\mathcal{B}''_{2j_2}$ and $\mathcal{B}'''_{2j_2}$ via identification of the dashed sides.

We call $\mathcal{B}''_{2j_2}$ and $\mathcal{B}'''_{2j_2}$ the \emph{descendants} of $\mathcal{B}_{1j_2}$. We also say that $\mathcal{B}_{2j}'$ is the \emph{descendant} of $\mathcal{B}_{1j}$ for all $j\neq j_2$. The disk sector $\mathcal{D}_2$, on the other hand,  will be called the \emph{insert at level} 2. Finally, the segments of $\mathcal{B}_2$ thus described are relabelled consecutively $\mathcal{B}_{21}, \dots, \mathcal{B}_{2,2m+2}$.

\bigskip

\textbf{Segments of} $\mathcal{B}_i$. In this way we continue getting for each $\mathcal{B}_i$ one insert and $2m + 2(i-1)$ descendants.

\bigskip
\textbf{The geometry of the} $\mathcal{B}_{ij}$. The segments are of two types:  \emph{circle sectors} of angle $\Theta$ and radius $b$  isometric to the models
\begin{equation}
D[{\Theta,b}] \defeq \{0\} \cup \{(\phi,r) \in \R^2 \mid 0\leq \phi \leq \Theta, 0<r<b  \} \ \text{with} \ ds^2 = r^2 d\phi^2 + dr^2,
\label{eq.circlesector}
\end{equation}
and \emph{ring sectors} of length $a$, height $b$ and lower curvature $\kappa$, isometric to the models
\begin{equation}
R[{a,b,\kappa}] \defeq \{(t,y)\in \R^2 \mid 0\leq t \leq a, \ 0\leq y < b \} \ \text{with} \ ds^2 = (1 + \kappa y)^2 dt^2 + dy^2,
\label{eq.ringsector}
\end{equation}
where we use the old fashioned notation $ds^2$ for the metric tensor. In \eqref{eq.circlesector}, $ds^2$ is the expression for the Euclidean metric in polar coordinates, but $\Theta$ is not limited to be smaller than $2\pi$. In \eqref{eq.ringsector}, $R[{a,b,\kappa}]$ is the same as the subset $\{(\phi,r) \in D[\Theta,R+b] \mid R\leq r < R + b\}$ with $R = \frac{1}{\kappa}$ and $\Theta = \frac{a}{R}$. However, the description is in terms of Fermi coordinates based on the side of length $a$ and $ds^2$ is the expression for the Euclidean metric in these coordinates. For $\kappa = 0$ the ring sector becomes a rectangle. 

\bigskip

\textbf{Descendants of a cone point}. The segments $\mathcal{B}_{ij}$ are ``catalogued horizontally'' along the parallel annuli $\mathcal{B}_i$. However, we may also catalogue them ``vertically'' as follows. Let $p$ be any of the cone points $p_{11}, \dots, p_{1m}, p_2, \dots, p_n$. This  point lies on some parallel line $\lambda_i$ and is the vertex of a circle sector $\mathcal{B}_{ij} \subset \mathcal{B}_i$ to which we now give the second name $\mathcal{B}_{p1}^1$. This is the first descendant of $p$. Its circular side, say $s_1$ on $\lambda_{i+1}$ has curvature $\kappa_1 = 1/b_i$. If $s_1$ happens to pass through the cone point $p_{i+1}$ on $\lambda_{i+1}$ (as is the case on the right in \textit{Figure} \ref{fig:fragmentedSector}) then $\mathcal{B}_{p1}^1$ has two descendants $\mathcal{B''}$, $\mathcal{B}'''$ across $s_1$ and an inserted circle sector between them. We ignore the latter and give the two descendants the second names $\mathcal{B}_{p2}^1$, $\mathcal{B}_{p2}^2$. If $s_1$ does not pass through $p_{i+2}$ then there is only one descendant across $s_1$ and we give it the second name $\mathcal{B}_{p_2}^1$. These either one or two descendants are ring sectors with the sides on $\lambda_{i+1}$ of curvature $\kappa_1$ and the sides on $\lambda_{i+2}$ of curvature $\kappa_2 = 1/(b_i + b_{i+1})$. Along their sides on $\lambda_{i+2}$ there are again neighbors and we proceed for them in the same way getting ring sectors $\mathcal{B}_{p3}^j$ with lower curvature $\kappa_2$ and upper curvature $\kappa_3 = 1/(b_{i}+b_{i+1}+b_{i+2})$. For them we proceed again in this manner, and so on, until we reach the outer boundary $\partial^{+}_w(\gamma)$ of $C_w^{+}(\gamma)$.

The segments $\mathcal{B}_{pk}^j$ thus sorted out are called \emph{the descendants} of $p$. If we glue them together along the sides that ought to be glued to the ignored inserts or to their equally ignored descendants, we get a circle sector isometric to $D[\Theta_p,\varrho_p]$, where $\varrho_p = \varrho_i$ is the distance of $p$ from $\partial^{+}_w(\gamma)$ (see Figure \ref{fig:fragmentedSector} where we may glue together the pairs of neighboring dotted sides). 

For better reference we call the union set $\mathcal{D}_p$ formed by the interiors of the descendants $\mathcal{B}_{pk}^j$ a \emph{fragmented embedding} of $D[\Theta_p,\varrho_p]$. Note that for $p\neq p'$ we have $\mathcal{D}_p \cap \mathcal{D}_{p'} = \emptyset$.

\bigskip

\textbf{Descendants of a side on $\gamma$}. Let $s_1, \dots, s_m$ be the sides of the rectangles $\mathcal{R}_1, \dots, \mathcal{R}_m$ arranged along $\gamma$ (\textit{Figure} \ref{fig:stripB1}), but now renamed $\mathcal{B}_{12}, \mathcal{B}_{14}, \dots, \mathcal{B}_{1,2m}$. For each $s = s_i$ we have descendants in the same way as for the cone points: give the second name $\mathcal{B}_{s1}^1$ to the rectangle that has side $s$. Adjacent to the side of $\mathcal{B}_{s1}^1$ that lies on $\lambda_2$ there are either one or two  descendants to which we give the second names $\mathcal{B}_{s2}^1$ respectively, $\mathcal{B}_{s2}^1, \mathcal{B}_{s2}^2$. They in turn have descendants  $\mathcal{B}_{s3}^j$ across $\lambda_3$, and so forth, until we get to the boundary $\partial_w^{+}(\gamma)$. The segments $\mathcal{B}_{sk}^j$ thus sorted out are called the \emph{descendants} of $s$.

In contrast to the descendants of a cone point the descendants of $s$ are all rectangles. If we glue them together in the same way as in the case of the descendants of the cone points we get a rectangle isometric to $R[\ell(s),w,0]$. The union set $\mathcal{R}_s$ formed by the interiors of the descendants $\mathcal{B}_{sk}^j$ will be called a \emph{fragmented embedding} of $R[\ell(s),w,0]$. In the same way as before, for $i \neq k$ we have $\mathcal{R}_{s_i} \cap \mathcal{R}_{s_k} = \emptyset$. The union $\mathcal{R}_{\gamma} := \mathcal{R}_{s_1} \cup \dots \cup \mathcal{R}_{s_m}$ is a fragmented embedding of $R[\ell(\gamma),w,0]$.

\bigskip

\textbf{Summary:} $C_w^{+}(\gamma)$ is the closure (in the relative topology of $C_w^{+}(\gamma)$) of the union of pairwise disjoint fragmented embedded rectangles and circle sectors of total area 
\begin{equation}
\boxed{
\area(C_w^{+}(\gamma)) = \ell(\gamma) \cdot w \ +\ \sum_{j=1}^m \Theta_{1j} \cdot \frac{w^2}{2} \ +\ \sum_{i=2}^n \Theta_i \cdot \frac{\varrho_i^2}{2}.
 }
 \label{eq:summary3}
\end{equation}
with $\Theta_{1j}$, $\Theta_i$, $\varrho_i$ defined in \eqref{eq:sumtheta1j}, \eqref{eq:coneangle}, \eqref{eq:distances}. In the case where the underlying sequence of cone points under a summation sign is void the sum must be read $0$. The formula is also valid in the case where the distances $\varrho_i$ are not all pairwise distinct.

\bigskip

For the proof of Theorem \ref{thm:mixed_simple} we add that, as follows from the construction, the closure $\overline{\mathcal{R}}_{\gamma}$ of the fragmented embedded rectangle can be decomposed into a union of \emph{isometrically} embedded rectangles $R_1, \dots, R_M$ with pairwise disjoint interiors where each is of height $w$ and some length $\ell_k$ (so that $ \ell_1 + \dots + \ell_M = \ell(\gamma)$).

\subsection{The capacities}\label{sec:thecapas}
We first estimate the capacity of an individual parallel strip $\mathcal{B}_i$ and then conclude for $C_w^{\pm}(\gamma)$ and $C_w(\gamma)$ by combination in three different ways.
For $s\in [0, w)$ we let $\lambda_{[s]}$ be the parallel line at distance $s$ from $\gamma$ in $C_w^{+}(\gamma)$. For the special case $s = \delta_i$ we have $\lambda_{[\delta_i]} = \lambda_i$. Now take $s \in [\delta_i, \delta_{i+1})$. Then $\lambda_{[s]}$ crosses (in a dispersed way) the fragmented embedded rectangle $\mathcal{R}_{\gamma}$ and the fragmented embedded sectors $\mathcal{D}_{p_{11}}, \dots, \mathcal{D}_{p_{1m}}$, $\mathcal{D}_{p_2}, \dots, \mathcal{D}_{p_n}$ at constant distance from the respective cone points. It consists therefore of a fragmented embedded straight line segment of length $\ell(\gamma)$ and fragmented embedded circular arcs of angles $\Theta_1, \Theta_2, \dots, \Theta_n$ (from \eqref{eq:sumtheta1j}, \eqref{eq:coneangle}) and respective radii $s=s-\delta_1, s-\delta_2, \dots, s-\delta_i$. As seen from the metric tensors in \eqref{eq.circlesector}, \eqref{eq.ringsector}, its length is therefore

\begin{eqnarray}
\nonumber
L(s) := \ell(\lambda_{[s]}) \quad  s\in [\delta_i, \delta_{i+1}), \quad i = 1,\ldots,n \text{ \ and \ }
L_i(s) := \left. L(s) \right |_{[\delta_i, \delta_{i+1})}.
\end{eqnarray}
It is practical to abbreviate
\begin{equation}
L_i := \ell(\lambda_i) = \ell(\gamma)  + \sum_{k=1}^{i-1} (\delta_i - \delta_k) \Theta_k, 
\qquad
T_i := \sum_{k=1}^{i} \Theta_k
\label{eq:LiTi}
\end{equation}
%
and to note that $L_i$ and $L_i(s)$ can then also be expressed in these forms:
\begin{equation}
L_i = \ell(\gamma) + \sum_{k=1}^{i-1} b_k T_k, \qquad 
L_i(s) = L_i + (s-\delta_i)T_i.
\label{eq:Li}
\end{equation}

To estimate $\capa(\mathcal{B}_i)$ we seek  $h : C_w^{+}(\gamma) \to \R$ with boundary conditions $0$ on $\lambda_i$ and $1$ on $\lambda_{i+1}$ that minimizes the integral $\int_{\mathcal{B}_i} \Vert dh \Vert^2$. We shall, however, restrict ourselves to functions that are constant along the distance curves $\lambda_{[s]}$. In this restricted form the problem is equivalent to minimizing an energy integral
\begin{equation}
\int_{a}^{b} \left(f'(s)\right)^2 \mathcal{L}(s) ds, \quad  \text{with constraints}   \quad f(a) = 0, f(b) = 1
\label{eq:minf1}
\end{equation}

By the Cauchy-Schwarz inequality and the boundary conditions we have,
\[
1=\left(\int_a^b f'(s)\,ds\right)^2
\leq
\left(\int_a^b f'(s)^2\mathcal{L}(s)\,ds\right)
\left(\int_a^b\frac{1}{\mathcal{L}(s)}\,ds\right).
\]
Consequently,
\begin{equation}
E(f_{\min}) = \left(\int_a^b\frac{1}{\mathcal{L}(s)}\,ds\right)^{-1} \leq \int_{a}^{b} \left(f'(s)\right)^2 \mathcal{L}(s) ds.
\label{eq:minf2}
\end{equation}
Equality holds if and only if
\[
f'(s)=\frac{C}{\mathcal{L}(s)}
\]
for some constant $C$. The boundary conditions imply that the unique minimizing function is
\[
f_{\min}(s)=
\displaystyle\int_a^s\frac{1}{\mathcal{L}(t)}\,dt \Big /
{\displaystyle\int_a^b\frac{1}{\mathcal{L}(t)}\,dt},
\]
and its energy is given in \eqref{eq:minf2}. With $\mathcal{L}(s) = L_i(s)$ we get the following upper bound for the capacity:

\begin{equation}
\boxed{
\capa(\mathcal{B}_i) \leq \frac{T_i}{\log\left(1 + \frac{b_i T_i}{L_i}\right)} \leq \frac{L_i}{b_i} + \frac{1}{2}T_i = \frac{1}{b_i^2}\area(\mathcal{B}_i).
}
\label{eq:capaBi}
\end{equation}

The second inequality is a simplification deduced from the elementary inequality  $\displaystyle \frac{x}{1+x/2} \leq \log(1+x)$, $(x>0)$.
For later use we denote by 

\begin{equation}
h_{\mathcal{B}_i} : \mathcal{B}_i \to \R
\label{eq:hBi}
\end{equation}
the function that is constant along the parallel lines $\lambda_{[s]}$ and achieves the minimal energy $T_i/{\log\big(1 + \frac{b_i T_i}{L_i}\big)}$ among \emph{all} the functions $\mathcal{B}_i \to \R$ that are constant along the $\lambda_{[s]}$.

We may now proceed to $\capa(C^{+}_w)$ in different ways with different results. One way is to take the test functions $h_{\mathcal{B}_i}$ on $\mathcal{B}_i$ from \eqref{eq:hBi}  that realize the bounds in \eqref{eq:capaBi} and to introduce the ``blended'' test function $g_{\textup{\tiny blend}} : C_w^{+}(\gamma) \to \R$ defined by the conditions
\begin{equation}
g_{\scriptscriptstyle{\text{blend}}} \big\vert_{\mathcal{B}_i}=  \frac{1}{w}\left( \delta_i + b_i h_{\mathcal{B}_i}\right), \quad i=1, \dots, n.
\label{eq:gblend}
\end{equation}
By \eqref{eq:capaBi} we get the following upper bound, where the second sum is the energy of $g_{\textup{\tiny blend}}$:
\begin{equation}
\capa(C^{+}_w) \leq \frac{1}{w^2} \sum_{i=1}^n b_i^2 \capa(\mathcal{B}_i) \leq \frac{1}{w^2} \sum_{i=1}^n \frac{b_i^2 T_i}{\log\left(1+ \frac{b_i T_i}{L_i}\right)} \leq \frac{1}{w^2} \area(C_w^{+}(\gamma)).
\label{eq:blendedbound}
\end{equation}
On the right hand side we may further use \eqref{eq:summary3}. As this bound is neither optimal nor transparent we use two modifications of the method to get the following theorem, part of which is Theorem \ref{thm:mixed_simple_intro}.
\begin{thm} Let $C^{+}_w(\gamma)$ be a half-collar of width $w$ around a simple closed geodesic $\gamma$. Let $\Theta_k$, $T_i $, $b_i$,  $L_i$, be the geometric invariants defined in \textup{(\ref{eq:sumtheta1j}, \ref{eq:coneangle}, \ref{eq:LiTi}, \ref{eq:diffdist}, \ref{eq:Li})}
and let, furthermore, $\Theta$ be the total of all essential cone angles in $C^{+}_w(\gamma)$:
\begin{equation*}
\Theta = \Theta_{11}+ \dots + \Theta_{1m} + \Theta_2 + \dots + \Theta_n.
\end{equation*}
Then
\begin{equation*}
\frac{\ell(\gamma)}{w} \leq \capa(C_w^{+}(\gamma)) \leq \left(\sum_{i=1}^n \frac{1}{T_i} \log\left(1 + \frac{b_i T_i}{L_i}\right)\right)^{-1} \leq \frac{\Theta}{\log\left(1 + \frac{w\Theta}{\ell(\gamma)}\right)} \leq \frac{\ell(\gamma)}{w} + \frac{\Theta}{2}.
\end{equation*}
Furthermore, the first upper bound is smaller than or equal to the bound in \eqref{eq:blendedbound}.
\label{thm:mixed_simple}
\end{thm} 

\begin{remm}
All quotients involving $T_i=0$ or $\Theta=0$ are interpreted by continuity; in particular, $T_i/\log(1+b_iT_i/L_i)$ has limiting value $L_i/b_i$, and $\Theta/\log(1+w\Theta/\ell(\gamma))$ has limiting value $\ell(\gamma)/w$.

There is no general inequality between the bounds $\frac{1}{w^2} \area(C_w^{+}(\gamma))$ and $\Theta/{\log\left(1 + \frac{w\Theta}{\ell(\gamma)}\right)}$.
\end{remm}

\begin{proof}[Proof of the theorem]
We first continue with the upper bounds. For the bound in the middle there are two ways to proceed. One way is to use the 

 \bigskip
\textbf{Inequality for nested ring domains}
\begin{equation}
\frac{1}{\capa(\mathcal{R})} \geq \sum_{i=1}^n \frac{1}{\capa(\mathcal{R}_i)} 
\label{eq:nested}
\end{equation}
which holds for any annulus $\mathcal{R}$ that is subdivided into nested sub-annuli $\mathcal{R}_i$ (e.g. \cite{lv}). Taking $\mathcal{R}_i = \mathcal{B}_i$ we get the inequality in the middle immediately from \eqref{eq:capaBi}. The second is to minimize the integral $\int_0^w f'(s)^2 L(s) ds$ with constraints $f(0) = 0$, $f(w) = 1$. By (\ref{eq:minf1}, \ref{eq:minf2}) the minimum is $\left(\int_0^w 1/L(s)ds\right)^{-1}$, thus the same bound. 

For the claims about the three other upper bounds we let $h_{\textup{\tiny min}}$ be the energy minimizer among those test functions that are constant along the parallel lines $\lambda_{[s]}$, whose energy is the term in the middle. Replacing it by the function that takes the values 
\[
f(s) = \frac{\log\left(1+\frac{s \Theta}{\ell(\gamma)}\right)}{\log \left(1+\frac{w \Theta}{\ell(\gamma)}\right)}
\]
along the lines $\lambda_{[s]}$. Evaluating $E(f)$ and using that $L(s) \leq \ell(\gamma) + s\cdot \Theta$ we get the bigger bound on the right. Replacing $h_{\textup{\tiny min}}$ by   $g_{\scriptscriptstyle{\text{blend}}}$ from \eqref{eq:gblend} we get the bigger (or equal) bound in \eqref{eq:blendedbound}, which proves the last sentence of the theorem. The right most bound in the theorem is obtained as in \eqref{eq:capaBi}.

For the lower bound on the left we consider the fragmented embedding $\mathcal{R}_{\gamma}$ of the rectangle $R[\ell(\gamma),w,0]$ whose closure is the union with disjoint interiors of isometrically embedded rectangles $R_1, \dots, R_M$, where each $R_i$ has a pair of opposite sides of length $w$ orthogonal to $\gamma$ and a pair of opposite sides of some length $\ell_i$ on $\gamma$ and $\partial_w^{+}(\gamma)$ so that $\ell_1 + \dots \ell_M = \ell(\gamma)$ (see the remark following  \eqref{eq:summary3}).

 Now let $F : C^{+}_w(\gamma) \to \R$ be the (harmonic) function that realizes the capacity of $C_w^{+}(\gamma)$ with $F = 0$ along $\gamma$ and $F=1$ along $\partial^{+}(\gamma)$. For each $i=1, \dots, M$, the restriction of $F$ to $R_i$ is a test function for $\capa(R_i)$ with respect to free boundary conditions along the sides of length $w$ of $R_i$. These capacities are $\capa(R_i) = \ell_i/w$ and we get

\begin{equation*}
\capa(C_w^{+}(\gamma)) = \iint_{C_w^{+}(\gamma)} \Vert dF \Vert^2 \geq \sum_{i=1}^M\iint_{R_i} \Vert dF \Vert^2 \geq \sum_{i=1}^M\capa(R_i) = \frac{\ell(\gamma)}{w}.
\end{equation*}
This settles the proof.
\end{proof}

For the full collar $C_w(\gamma)$ one can combine the bounds of $\capa(C_w^{+})$ and $\capa(C_w^{-})$ via the inequality of nested ring domains. We shall, however, restrict ourselves to a weaker form in which the influence of the distribution of the cone points in the collar comes out more clearly.
This is done in Theorem \ref{thm:two-sided_intro} of the introduction which we reproduce here for better overview.

\bigskip
The labelling of the essential cone angles in Theorem \ref{thm:two-sided} is not related to the labelling in Theorem \ref{thm:mixed_simple}.
%
\begin{thm}[Two-sided collars] Let $p_1, \dots, p_N$ with essential cone angles $\Theta_1, \dots, \Theta_N$ be the cone points of $S$ that lie in $C_w(\gamma)$ and let $\varrho_1, \dots, \varrho_N$ be their distances to the boundary $\partial C_w(\gamma)$. Then
\begin{equation*}
\frac{\ell(\gamma)}{2w} \leq \capa(C_w(\gamma)) \leq \frac{\area(C_w(\gamma))}{4w^2} = \frac{\ell(\gamma)}{2w} + \frac{1}{4w^2}\sum_{k=1}^{N} \Theta_k \cdot \frac{\varrho_k^2}{2}.
\end{equation*}
\label{thm:two-sided}
\end{thm} 

\begin{proof}
For the lower bound: The fragmented embeddings of the rectangles $R[\ell(\gamma),w,0]$ in $C_w^{+}(\gamma)$ and $C_w^{-}(\gamma)$ together yield a fragmented embedding of $[0, \ell(\gamma)] \times [-w,w]$ in $C_w(\gamma)$ whose closure is the union of isometrically embedded rectangles $[a_k, a_{k+1}] \times [-w,w]$, $k=1, \dots, K$, for some $K$, with $\sum_{k=1}^K (a_{k+1}-a_k) = \ell(\gamma)$. We may thus conclude as in the proof of Theorem \ref{thm:mixed_simple}.

For the upper bound: We use the test function $h_1$ that has value $\frac{1}{2}$ on $\gamma$ and increases linearly to $1$ on the left-hand side $C^{+}_w(\gamma)$ of $\gamma$ and decreases linearly to $0$ on the right-hand side $C^{-}_w(\gamma)$:
\begin{equation*}
\def\arraystretch{1.3}
     h_1(q) = \left \{ \begin{matrix} \frac{1}{2} + \frac{\dist(q,\gamma)}{2w}  \\ \frac{1}{2} - \frac{\dist(q,\gamma)}{2w} \end{matrix} \text{ \ \ if \ \ }  \begin{matrix} q \in C^{+}_w(\gamma) \\ q \in C^{-}_w(\gamma) \end{matrix} \right. .
\end{equation*}
Its gradient has squared norm $\Vert dh_1 \Vert^2 = \frac{1}{4w^2}$ and the bound follows from the area formula \eqref{eq:summary3}.
\end{proof}

\section{Short curves and collars on translation surfaces}\label{sec:shortcurvcoll}

Our next goal (in Section \ref{sec:Jacobian}) is to give upper bounds on short vectors in the Jacobian lattice of a translation surface based on capacities of collars around short curves. For this we need short curves with collars of a certain width which we first collect in this section. 

It is convenient to work with the \emph{maximal collar width} $\omega_{\gamma}$ of a simple closed geodesic $\gamma$ which is defined as
\begin{equation}
\omega_{\gamma} \defeq \sup\{w >0 \mid \text{the collar $C_w(\gamma)$ is defined} \}.
\label{eq:maxcolwidth}
\end{equation}
Since the $C_w(\gamma)$ are homeomorphic to the \emph{open} annulus $\Sh^1 \times (-1,1)$ the supremum is actually a maximum. For all $w < \omega_{\gamma}$ the closure $\overline{C_w(\gamma)}$ is homeomorphic to $\Sh^1 \times [-1,1]$, for $C_{\omega_{\gamma}}(\gamma)$ this fails to be the case.

A major tool is the Collar Lemma \ref{lem:cyl_sys_intro} yielding for any \emph{straight} (Definition \ref{def:straight_intro}) closed geodesic $\alpha$ the lower bound
\begin{equation}
\omega_{\alpha} \geq \frac{\sy(S)}{4}.
\label{eq:cyl_sys}
\end{equation}
\begin{proof}
We reproduce the argument for convenience. Since $\omega_{\alpha}$ is the only value $w \in (0, \omega_{\alpha}]$ for which $\overline{C_w(\alpha)}$ is not homeomorphic to $\Sh^1 \times [-1,1]$ there are two geodesic arcs $\delta_1$, $\delta_2$ emanating ``perpendicularly'' from their initial points $q_1, q_2$ on $\alpha$  and meeting ``geodesically'' at their common endpoint $q$. Here, ``geodesically'' means that both angles formed by $\delta_1$, $\delta_2$ at $q$ are greater or equal $\pi$ (equal to $\pi$ if $q$ is not a cone point) so that $\delta_1$ and $\delta_2$ together form a geodesic arc $\delta$; and ``perpendicularly'' means that at either initial point the two angles between $\delta$ and $\alpha$ are both greater or equal $\pi$ (equal to $\pi$ if the initial point is not a cone point).
\textit{Figure} \ref{fig:sys} illustrates this for the case where $\delta_1$ and $\delta_2$ leave $\alpha$ on the same side.

\begin{figure}[h!]
 \begin{center}
 \leavevmode
 \SetLabels
\L(.70*.70) $\overline{C_{\omega_{\alpha}}(\alpha)}$\\
\L(.70*.06) $\alpha$\\
\L(.16*.335) $\alpha'$\\
\L(.55*.375) $\alpha''$\\
\L(.31*1.00) $q$\\
\L(.25*-0.03) $q_1$\\
\L(.40*.28) $q_2$\\
\L(.23*.65) $\delta$\\
\endSetLabels
\AffixLabels{%
\includegraphics[height=3.5cm,width=6cm]{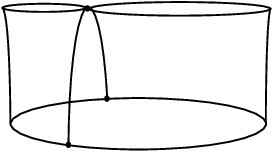}}
\end{center}
\caption{The closure $\overline{C_{w_{\alpha}}(\alpha)}$ of the maximal collar of $\alpha$ self-intersects in  a point $q$.}
\label{fig:sys}
\end{figure}
The couple $q_1$, $q_2$ separates $\alpha$ into two arcs $\alpha'$, $\alpha''$ and we let $\alpha'$ be the shorter one (we may possibly have $\ell(\alpha')=0$). Since $\alpha$ is straight we have
\begin{equation*}
\ell(\delta) \geq \ell(\alpha').
\end{equation*}
The combined curve $\delta \alpha'$ (from $q_1$ along $\delta$ to $q_2$ then back along $\alpha'$ to $q_1$) is simple closed and, by the Gauss-Bonnet theorem, cannot be homotopically trivial. It is therefore not shorter than the systole. Hence,
\begin{equation*}
\ell(\delta) + \ell(\alpha') \geq \sy(S).
\end{equation*}
The two inequalities together imply $2 \ell(\delta) \geq \ell(\delta) + \ell(\alpha') \geq \sy(S)$. Since $\ell(\delta) = 2 \omega_{\alpha}$ this proves \eqref{eq:cyl_sys} respectively, Lemma \ref{lem:cyl_sys_intro}.
\end{proof}

Concerning upper bounds we shall use the following two results. By \cite{bdmm1}, Theorem 1.2, every translation surface $S$ of genus $g\geq2$ and area $4\pi g$ has $g$ homologically independent loops $(\alpha_k)_{k=1,\ldots,g}$ that can be extended to a basis of $H_1(S,\Z)$ and satisfy
\begin{equation}
\ell(\alpha_k)\leq\frac{70g}{g-k+1}\log(g-k+2),\qquad k=1,\ldots,g.
\label{eq:lengths_general}
\end{equation}
In particular, the homology systole satisfies $\sy_h(S)\leq70\log(g+1)$. For surfaces in the stratum $\mathcal{H}(2g-2)$, \cite{bdmm2}, Theorem 1.1 gives the stronger estimate:

\begin{thm}[Surfaces with one cone point] Let $S\in\mathcal{H}(2g-2)$ be a translation surface of genus $g\geq2$ and area $4\pi g$. Let $\ell_1=\sdl(S)$ be the length of a shortest saddle connection. Then there exist $g$ homologically independent saddle loops $(\alpha_k)_{k=1,\ldots,g}$ that can be extended to a homology basis for $H_1(S,\Z)$ such that
\begin{equation*}
\ell(\alpha_k)\leq
\sqrt{\frac{16g-(g+k-2)\ell_1^2}{g-k+1}}
\leq4\sqrt{\frac{g}{g-k+1}},\qquad k=1,\ldots,g.
\end{equation*}
\label{thm:one_cone_lengths}
\end{thm}

For the Jacobian lattice we shall work with the following concept:

\begin{defi}[Minimal sublattice basis] Let $A$ be a set of $2g$ non-separating simple closed geodesics $(\alpha_i)_{i=1,\ldots,2g}$ on $S$ such that 
\begin{itemize}
\item[i)] the $([\alpha_i])_i$ are linearly independent in $H_1(S,\R)$  
\item[ii)] the $([\alpha_i])_i$ generate a sublattice of rank $2g$ in $H_1(S,\Z)$. 
\end{itemize} 
Let $\mathcal{H}$ be the set of all such sets. For $A = \{ (\alpha_i)_{i=1,\ldots,2g} \}$
and $B = \{  (\beta_i)_{i=1,\ldots,2g} \}$ in $\mathcal{H}$ where 
\begin{eqnarray*}
         \ell(\alpha_1)  &\leq & \ell(\alpha_2) \leq \ldots \leq \ell(\alpha_{2g} )  \text{ \ and \ }\\
         \ell(\beta_1)  &\leq & \ell(\beta_2) \leq \ldots \leq \ell(\beta_{2g} ).
\end{eqnarray*}
we define a partial ordering in the following way: $A < B$ iff 
\begin{equation*}
      \ell(\alpha_i) \leq \ell(\beta_i) \quad \forall i \in \{1,2,\ldots,2g\} \text{ \ and \ } \exists j \in \{1,2,\ldots,2g\}, \text{ such that }  \ell(\alpha_j) < \ell(\beta_j).
\end{equation*}
We say an element $A \in \mathcal{H}$ is a \textit{minimal sublattice basis} of $H_1(S,\Z)$  if there is no smaller element in the partial ordering.   
\end{defi}

Using this definition we show:
\begin{lem} Let $A = \{ (\alpha_i)_{i=1,\ldots,2g} \} \in \mathcal{H}$ be a minimal element, then the geodesics  $(\alpha_i)_{i=1,\ldots,2g}$ are straight.
\end{lem}
\begin{proof} 
We argue by contradiction. Suppose that w.l.o.g.\ $\alpha_1 \in A$ is not straight. Then there are two points $q_1$ and $q_2$ on $\alpha_1$ that divide $\alpha_1$ into two arcs $\alpha'$ and $\alpha''$ and a geodesic arc $\delta$ connecting these two points, such that
\begin{equation}
        \ell(\delta) < \ell( \alpha') \text{ \ \ and \ \ }  \ell(\delta) < \ell( \alpha'').
\label{eq:shortcut}        
\end{equation}
Let $\beta_1$ and $\beta_2$ be the closed geodesics in the respective free homotopy classes of $\alpha' \cdot \delta$ and $\delta^{-1} \cdot \alpha''$, respectively. Then
\begin{equation}
         [\alpha_1] = [\beta_1] + [\beta_2] \in H_1(S,\Z).
\label{eq:sum}         
\end{equation}
Furthermore, by \eqref{eq:shortcut}
\[
     \ell(\beta_1) < \ell( \alpha_1) \text{ \ and \ } \ell(\beta_2) < \ell( \alpha_1).
\]  
Now either $\beta_1$ or  $\beta_2$ is linearly independent of $\{\alpha_2,\alpha_3, \ldots, \alpha_{2g} \}$, because, otherwise, by equation \eqref{eq:sum} $\alpha_1$ is also in the span of $\{\alpha_2,\alpha_3, \ldots, \alpha_{2g} \}$, contradicting the linear independence of $A$. \\
Hence, we can replace $\alpha_1$ by either $\beta_1$ or $\beta_2$ to obtain a set in $\mathcal{H}$ that is shorter than $A$ with respect to the partial ordering. This is a contradiction to the minimality of $A$ and the
proof is complete. \end{proof}

In summary, given a basis $B$ for $H_1(S,\Z)$, the previous lemma shows that we can always find a corresponding minimal sublattice basis $A$ that is shorter or equal with respect to the partial ordering all of whose loops are straight. Furthermore, by \cite{bmm1}, Remark 4.8 $A$ can be extended to a straight generating set $\mathcal{G}$ for $H_1(S,\Z)$. All loops in $\mathcal{G}$ then have a collar of width $\frac{\sy(S)}{4}$. Applying the preceding lemma to bases extending the short loops from \eqref{eq:lengths_general} and Theorem \ref{thm:one_cone_lengths}, respectively, gives: 

\begin{thm}[Lengths and collars] Let $S$ be a translation surface of genus $g\geq 2$ and area $4\pi g$ and let $\sy(S)$ be the systole of $S$. Then there is a minimal sublattice basis $A=(\alpha_k)_{k=1,\ldots,2g}$ of simple closed geodesics in $H_1(S,\Z)$ ordered by length, such that  
\begin{itemize} 

\item[i)] Each $\alpha_k$ is straight and has a collar of width $\frac{\sy(S)}{4}$.

\item[ii)] For the first $g$ loops we have
\[
\ell(\alpha_k)\leq\frac{70g}{g-k+1}\log(g-k+2),\qquad k=1,\ldots,g.
\]
\item[iii)] If $S\in\mathcal{H}(2g-2)$ then for the first $g$ loops we have
\begin{equation*}
\ell(\alpha_k)\leq4\sqrt{\frac{g}{g-k+1}},\qquad k=1,\ldots,g.
\end{equation*} 
\end{itemize}
\label{thm:lengths_collars}
\end{thm}

We conclude the section with an algebraic property which is somewhat folklore in the literature.

\begin{lem}\label{L:dualcollarbasis}
If $\beta_1,\dots,\beta_k$ are simple closed geodesics on $S$ whose homology classes form a basis of a rank $k$ sublattice $L\subset H_1(S,\Z)$, then the dual collar forms $\duc{\beta}_1,\dots,\duc{\beta}_k$ form a basis of a rank $k$ sublattice $P(L)\subset H^1(S,\Z)$. If $k=2g$, the index of $P(L)$ equals the index of $L$. In particular, an integral homology basis gives an integral cohomology basis.
\end{lem}
\begin{proof}
Take an auxiliary canonical homology basis of simple closed curves $\alpha_1, \dots, \alpha_{2g}$ with the intersection numbers
\begin{equation*}
\inter(\alpha_{2k-1},\alpha_{2k}) = -\inter(\alpha_{2k},\alpha_{2k-1}) = 1, \ (k=1,\dots,g), \ \text{all other}  \ \inter(\alpha_i,\alpha_j)=0,
\end{equation*}
and let $\sigma_1, \dots, \sigma_{2g}$ be the dual basis for $H^1(S,\Z)$ defined by the conditions

%
$\int_{\alpha_i} \sigma_j = \delta_{ij}$ for $i,j = 1, \dots, 2g$.
%
A duality isomorphism $P : H_1(S,\Z) \to H^1(S,\Z)$ can be defined basis wise by
\begin{equation*}
P(\alpha_{2k-1}) = \sigma_{2k}, \ P(\alpha_{2k}) = {-}\sigma_{2k-1},
\quad (k=1, \dots, g).
\end{equation*}
By its design we have for the members of the canonical basis
$\int_{\alpha_j} P(\alpha_i) = \inter(\alpha_i,\alpha_j)$ for $i,j = 1,\dots, 2g$.
By the linearity of $P$ and $\inter$, therefore for any closed curve $\beta$
\begin{equation*}
\medint\int_{\alpha_j} P(\beta) = \inter(\beta,\alpha_j), \quad (j = 1,\dots, 2g).
\end{equation*}
If $\beta$ is a simple closed geodesic, then the dual collar form $\duc{\beta}$ also has these periods:
\begin{equation*}
\medint\int_{\alpha_j} \duc{\beta} = \inter(\beta,\alpha_j), \quad (j = 1,\dots, 2g),
\end{equation*}
as can be visualised by representing the cohomology class of $\duc{\beta}$ by a differential form that is zero outside a small distance neighborhood of $\beta$. Since cohomology classes are uniquely determined by their periods over a homology basis it follows that $\duc{\beta} = P(\beta)$. Since $P$ is an isomorphism we conclude that $\{\duc{\beta}_1,\dots,\duc{\beta}_k\}=\{P(\beta_1),\dots,P(\beta_k)\}$ is a basis of $P(L)$, which has rank $k$. Moreover, $P$ induces an isomorphism $H_1(S,\Z)/L\cong H^1(S,\Z)/P(L)$, so the indices agree when $k=2g$.
\end{proof} 
\begin{rem}
The relation $\duc{\beta} = P(\beta)$ also shows that the duality map $P : H_1(S,\Z) \to H^1(S,\Z)$ in the preceding proof does not depend on the choice of the basis.
\end{rem}

\section{The Jacobian of a translation surface in $\mathcal{H}(1,1,\ldots,1)$}\label{sec:Jacobian}

We apply the results of the preceding sections to the Jacobian lattice. To get the necessary area bounds we shall estimate the number of cone points in a collar.

\subsection{Upper bound on the number of cone points in a collar}

\begin{thm} Let $S$ be a translation surface of genus $g \geq 2$ in the stratum $\mathcal{H}(1,1,\ldots,1)$ and let $\sdl(S)$ be the length of a shortest saddle connection.  Let $\alpha \in H_1(S,\Z)$ be a non-separating simple closed straight curve and $\duc{\alpha}$ its dual harmonic collar form. Let $\Theta$ be the total sum of the essential cone angles of the cone points in the collar $C_w(\alpha)$, $w = \frac{1}{4}\sdl(S)$. Then
\[
    \| \mathbf{v}_\alpha \|^2 =  E(\duc{\alpha}) \leq   \frac{2\ell(\alpha)}{\sdl(S)}   + \frac{\Theta}{8}  <    \frac{ 3.6}{\sdl(S)} \cdot \ell(\alpha).
\]
Here $\mathbf{v}_\alpha$ is $\duc{\alpha}$ interpreted as a vector in the Jacobian lattice $\boldsymbol{\Lambda}(S)$.
\label{thm:Jac_energy}
\end{thm} 

This is a slightly more detailed version of Theorem \ref{thm:Jac_energy_intro} from the introduction. 
\begin{proof}  We first gather the following facts where we abbreviate $c = \sdl(S)$.
\begin{itemize}
\item[1.)] By \eqref{eq:Euler} the essential cone angle at each cone point is $2\pi$. 
\item[2.)] As $\alpha$ is straight, it has a collar $C_w(\alpha)$ of width (Collar Lemma \ref{lem:cyl_sys_intro})
\[
w \geq \frac{\sy(S)}{4} \geq \frac{c}{4}.   
\]
\item[3.)] Let now $C_w(\alpha)$ be the collar of width $w = \frac{c}{4}$. As the distance between two distinct cone points is greater than or equal to $c$, the collar can contain at most $ \displaystyle \frac{2 \ell(\alpha) }{c} $ cone points. This can be seen in the following way:\\
Let $(p_i)_{i}$ be the collection of cone points in $C_w(\alpha)$. For each $p_i$ let $q_i$ be the orthogonal projection of $p_i$ on $\alpha$ in $C_w(\alpha)$ via the shortest path towards $\alpha$, meaning that in $C_w(\alpha)$  we have
\[
       \dist(p_i,q_i) =  \dist(p_i,\alpha).
\]
We may assume that the $(q_i)_i$ and therefore also the $(p_i)_i$ are ordered in direction of the oriented curve $\alpha$. Consider without loss of generality $p_1$ and $p_2$. Then
\[
    \dist(p_1,q_1) =  \dist(p_1,\alpha) < \frac{c}{4} \text{ \ and \ }  \dist(p_2,q_2) = \dist(p_2,\alpha) < \frac{c}{4}.
\]
With these inequalities and the triangle inequality we have
\begin{eqnarray*}
c \leq \dist(p_1,p_2) &\leq& \dist(p_1,q_1)  +   \dist(q_1,q_2) + \dist(p_2,q_2) \\
                      &<& \frac{c}{2} +  \dist(q_1,q_2)\,.  \\
        \text{ So \ \  }     \frac{c}{2}   &< &   \dist(q_1,q_2).
\end{eqnarray*}
Hence, the projections on $\alpha$ of the cone points must have pairwise distances of at least $\frac{c}{2}$. That means that there can be at most
\[
 \left \lfloor \frac{ \ell(\alpha) }{c/2} \right \rfloor \leq    \frac{2 \ell(\alpha)}{c}  
\] 
such points and therefore also only that many cone points in $C_w(\alpha)$.
\end{itemize}

With the given estimates and Theorem \ref{thm:two-sided} we get\[
    \| \mathbf{v}_\alpha \|^2   = E(\duc{\alpha}) \leq \capa(C_w(\alpha)) \leq \frac{2\ell(\alpha)}{c}   + \frac{\Theta}{8} \leq   \frac{1}{4} \cdot \left( \frac{8}{c} \ell(\alpha) + \pi  \frac{2 \ell(\alpha) }{c}   \right) \leq \frac{2+\pi/2}{c} \cdot \ell(\alpha) <  \frac{ 3.6}{c} \cdot \ell(\alpha). 
\]

This proves Theorem \ref{thm:Jac_energy}.
\end{proof}

Together with Theorem \ref{thm:lengths_collars} and Lemma \ref{L:dualcollarbasis} we get 

\begin{thm}[Jacobian lattice] Let $S$ be a translation surface of genus $g\geq 2$  and area $4\pi g$ in the stratum $\mathcal{H}(1,1,\ldots,1)$.  Let $\sdl(S)$ be the length of a shortest saddle connection in $S$ and $\alpha$ be a homology systole.  
\begin{itemize} 
\item[i)] Then a shortest non-zero lattice vector $\mathbf{v}_1$ in the lattice of the Jacobian torus $J(S)$ satisfies 
\[
\|\mathbf{v}_1\|^2 \leq \frac{252}{\sdl(S)} \cdot \log(g+1). 
\]
\item[ii)] There is a minimal sublattice basis $\mathcal{B} = (\mathbf{v}_k)_{k=1,\ldots, 2g}$ of lattice vectors in the lattice of the Jacobian $J(S)$ ordered by length, such that for the first $g$ vectors we have
\begin{equation*}
\|\mathbf{v}_k \|^2 \leq \frac{252g}{(g-k+1)\sdl(S)} \cdot \log(g-k+2), \qquad k=1,\ldots,g.
\end{equation*} 
\end{itemize}
\label{thm:Jac_lengths}
\end{thm}

This is Theorem \ref{thm:Jac_lengths_intro} from the introduction. Indeed, multiply the length bounds in Theorem \ref{thm:lengths_collars} ii) by $3.6/\sdl(S)$ and apply Lemma \ref{L:dualcollarbasis}. Ordering the resulting lattice vectors by length preserves the bounds, since their right-hand sides increase with $k$. Passing to a minimal sublattice basis can only decrease these ordered lengths. 

\subsection{Dependence on the length of the shortest saddle connection}\label{sec:Depsaddle}

We recall that the stratum $\mathcal{H}(1,1 ,\ldots, 1)$ is the largest and the only one with full dimension. The question remains however, what upper bound we should put on the length of the shortest saddle connection to exclude only a thin part of the moduli space of translation surfaces in this stratum. That this is a non-trivial question can be seen in the following way: By \cite{ch} we have that there is always a number of short saddle connections in $S$:

\begin{cor}[Short saddle connections in  $\mathcal{H}(1,1,\ldots,1)$ ] Let $S$ be a translation surface of genus $g$ in the stratum $\mathcal{H}(1,1,\ldots,1)$. Then there exist $ g-1 $ saddle connections $\delta_1, \delta_2, \dots, \delta_{g-1}$ such that 
\[
 \frac{\ell(\delta_k)^2}{\area(S)}  \leq \frac{1}{\pi(g -k)}  \text{ \ for \ } k \in \{1,2, \ldots,g-1\}. 
\]        
\label{cor:saddle_111}
\end{cor}  

The upper bound on $\ell(\delta_1)$ was improved in \cite{bg} where the authors showed that for $S$ in $\mathcal{H}(1,1,\ldots,1)$ we have
\[
      \frac{\sdl(S)^2}{\area(S)}  \leq \frac{1}{2\sqrt{3}(g-1)} 
\]
So with $\area(S) = 4\pi g$, we have that always $\sdl(S) \leq 2.7$, independently of the genus of $S$. Recently the following result was obtained in \cite{mrr} emulating the ideas of \cite{mp}:

\begin{cor}  Let $\ell(\delta_1)$ be the length of the shortest saddle connection of a translation surface of genus $g$ and area $1$ in the stratum $\mathcal{H}(1,1,\ldots,1)$, then with respect to a certain probability measure $\mathbb{P}_g$:
\begin{equation}
\lim_{g \to \infty} \mathbb{P}_g \left(\ell(\delta_1) < \frac{\epsilon}{g}  \right) \simeq 8\pi \epsilon^2 \text{ \ \ as \ \ } \epsilon \to 0. 
\label{eq:saddle}
\end{equation}
\label{cor:saddle_rand}
\end{cor}  
Scaling the surface $S$ of unit area to a surface $S'$ of area $4\pi g$ we get for $\ell(\delta_1) \in S$ and the corresponding shortest saddle connection $\ell(\delta'_1) \in S'$:
\[
\frac{\ell(\delta'_1)^2}{4\pi g} = \frac{\ell(\delta_1)^2}{1} \text{ \ \ or \ \ } \ell(\delta_1)  = \frac{\ell(\delta'_1)}{\sqrt{4\pi g}}.
\]

Setting $\epsilon' = \epsilon \cdot \sqrt{4\pi}$ in Equation \eqref{eq:saddle} we get for a surface of area $4\pi g$ with a shortest saddle connection $\delta'_1$
\begin{equation}
\lim_{g \to \infty} \mathbb{P}_g \left(\ell(\delta'_1) < \frac{\epsilon'}{\sqrt{g}}  \right) \simeq 2 \cdot (\epsilon')^2 \text{ \ \ as \ \ } \epsilon' \to 0. 
\label{eq:saddle_scale}
\end{equation}
Our upper bound in Theorem \ref{thm:Jac_energy} depends on $c = \ell(\delta'_1)$. Equation \eqref{eq:saddle_scale} says that a generic surface in the stratum $\mathcal{H}(1,1,\ldots,1)$ has a shortest saddle connection of order $\frac{1}{\sqrt{g}}$. This means our estimates recover the logarithmic bound in Theorem \ref{thm:Jac_lengths} i) proven in \cite{bs} only for small genera or a thin part of the stratum $\mathcal{H}(1,1,\ldots,1)$. This might be, not exclusively, due to one of the following reasons:

\begin{itemize}
\item the upper bound on the energy depends on the systole rather than the shortest saddle connection 
\item in general only a small fraction of cone points are in the collar of a geodesic of a minimal sublattice basis 
\item the cone points that do not lie on the geodesic contribute little to the energy
\item there are always short simple closed geodesics that do not pass through a cone point
\end{itemize}

\section{The Jacobian of a translation surface in $\mathcal{H}(2g-2)$}
Surfaces in the stratum $\mathcal{H}(2g-2)$, i.e those with only one cone point have particular features. By \cite{bg} for instance, the systoles have a uniform upper bound:


\begin{thm}[Boissy-Geninska] Let $S$ be a translation surface of genus $g \geq 2$ in the stratum $\mathcal{H}(2g-2)$ of area $4\pi g$. Then
\[
    \frac{\sy(S)^2}{\area(S)} \leq \frac{2}{\sqrt{3} \cdot (2g-1)} \text{ \ or \ } \sy(S) \leq \sqrt{\frac{8 \pi g }{\sqrt{3} \cdot (2g-1)}}
\]  
\end{thm}
In \cite{bg} the result is stated in terms of the shortest saddle connection and for all strata. However, in the stratum with one cone point we have also the following feature:
\begin{lem}
Let $S \in \mathcal{H}(2g - 2)$. Then
\vspace{-6pt}
\begin{itemize}
\setlength{\itemsep}{-3pt}
\item[--] every shortest saddle connection is a systole,
\item[--] every systole is non separating.
\end{itemize}
\label{lem:systatp}
\end{lem}

\begin{proof}
We include a proof, for convenience. We owe the arguments for (ii) to Daniel Massart and Gabriela Weitze Schmith{\"u}sen.

(i) The shortest saddle connection is a simple closed curve and therefore not shorter than the systole. Conversely, any systolic geodesic can be parallel translated to the cone point so as to become a saddle connection and is therefore not shorter than the shortest saddle connection.

(ii) Let $\alpha$ be a shortest saddle connection on $S$. Represent $S$ as the quotient with respect to parallel side identification of a union $P$ of polygons in the Euclidean plane. In $P$ the directed curve $\alpha$ shows up as a union $\alpha_1, \dots, \alpha_k$ of directed line segments, each going from the boundary of $P$ to the boundary of $P$. As $\alpha$ is a shortest saddle connection it follows from (i) that it meets the cone point $p$ only once (respectively, only at the beginning and at the end if we view $\alpha$ as a parametrized curve starting at $p$). It follows that the union $\alpha_1 \cup \dots \cup \alpha_k$ on $P$ meets exactly two of the vertices of $P$ that correspond to $p$. This implies that
\begin{center}
the directed parallel segments $\alpha_1, \dots, \alpha_k$ all have the same direction.
\end{center}
The latter implies that at least one of the harmonic forms $dx, dy$ on the Euclidean plane $\{ (x,y) \mid x \in \R, y \in \R \}$ has non zero integral over the union  $\alpha_1\cup \dots\cup \alpha_k$ The differentials $dx, dy$ descend to harmonic forms on the quotient $S$. Hence there exists a harmonic differential on $S$ with non zero integral over $\alpha$ and $\alpha$ cannot be homologically trivial.

If one prefers a purely geometric argument one may argue like this: Choose a point $m$ on $\alpha$ and a direction $v$ not parallel to $\alpha$ Take it in general direction, meaning such that the geodesic ray $\beta$ starting at $m$ with direction $v$ does not meet the cone point $p$. By the Poincaré recurrence theorem \cite{am}, Section 5.1.1, $\beta$ must return to $\alpha$, for a first time. Since the $\alpha_i$ all have the same direction, $\beta$ arrives at $\alpha$ on the side opposite to $v$. This can happen only if $\alpha$ is not separating.
\end{proof}

With this we now prove the energy estimates for the collar forms in Theorem \ref{thm:Jac_energy_H2g-2_intro} and \ref{thm:Jac_H(2g-2)_intro}.

\bigskip

Let first $\alpha \in H_1(S,\Z)$ be any non-separating simple closed \emph{straight} geodesic that passes through the cone point $p$ and let $\ell(\alpha) $ be its length. The Collar Lemma \ref{lem:cyl_sys_intro} tells us that $\alpha$ has a collar $C_w(\alpha)$ with 
\begin{equation}
          w \geq \frac{\sy(S)}{4}.
\label{eq:wl}          
\end{equation}
Let $C^{+}_w(\alpha)$, $C^{-}_w(\alpha)$ be the two half-collars of $C_w(\alpha)$ and let $D^{+}$, $D^{-}$ be the corresponding disk regions at $p$ with angles $\Theta^{+}$, $\Theta^{-}$ that sum up to the essential cone angle 
\begin{equation}
          \Theta=\Theta^{+} + \Theta^{-} =4 \pi(g-1).
\label{eq:Theta2g2}          
\end{equation}

(by \eqref{eq:essconeangle} and \eqref{eq:Euler}). We work on the half collars individually, beginning with $C^{+}_w(\alpha)$.

Our goal is to define a test function on $C^{+}_w(\alpha)$ that satisfies the conditions of the capacity problem by taking advantage of the low energy functions on disk regions provided by  Theorem \ref{thm:Eu_approx} in the Appendix.

To meet the boundary conditions  of the theorem, we first scale the surface $S$ such that the half-collar has width
\begin{equation}
     w  = 1. 
\label{cond:w}     
\end{equation}
We proceed differently for small and big $\Theta^{+}$. Assume first (the interesting case) that $\Theta^{+} \geq 2\pi$. We write
\[
         C^{+}_1(\alpha) = \tilde{R} \cup D^{+},
\]
where $\tilde{R} = [0,\frac{1}{w}\ell(\alpha)] \times [0,1]$ is the flat strip of the half collar ($\ell(\alpha)$ is the original and $\frac{1}{w} \ell(\alpha)$ the scaled length of $\alpha$). To make use of the harmonic function constructed in the Appendix we consider the subset
\[
\tilde{R}_\epsilon =[0,\tfrac{1}{w}\ell(\alpha)] \times [\epsilon,1] ,
\]
with $\epsilon \in (0,1)$ to be adjusted below. On $\tilde{R}_\epsilon$ we use the linear function $M$ that increases linearly from $0$ on $[0,\tfrac{1}{w}\ell(\alpha)] \times \{ \epsilon \}$ to $1$ on $[0,\tfrac{1}{w}\ell(\alpha)] \times \{ 1 \}$. Let furthermore $D_\epsilon^{+} \subset D^{+}$ be given in polar coordinates by 
\[
   D_\epsilon^{+}
=\{(r,\phi): \epsilon\leq r \leq 1,\;0\leq \phi\leq \Theta^{+} \}.  
\] 
In the first half of $D_\epsilon^{+}$, where $\phi \in [0,\frac{1}{2}\Theta^{+}]$ we use the harmonic function $u_{\epsilon}$ described in the Appendix that matches the linear function $M$ at $\phi =0$ and gradually changes into a logarithmic function at $\phi = \frac{1}{2}\Theta^{+}$. In the second half of $ D_\epsilon^{+}$ where $\phi \in [\frac{1}{2}\Theta^{+},\Theta^{+}]$ we use the harmonic function $\tilde{u}_{\epsilon}$ with swapped vertical boundary conditions going from logarithmic to linear to match the conditions on the strip $\tilde{R}_\epsilon$ again. 
With the test function obtained by pasting $M$ and $u_{\epsilon}$ together we obtain the upper bound for the capacity
\[
             \capa(C_w^{+}(\alpha)) \leq E(M) + E(u_{\epsilon}) + E(\tilde{u_{\epsilon}}) \leq   \frac{\ell(\alpha)}{(1-\epsilon)w}  + 2 E(u_{\epsilon}) .
\]
By Theorem \ref{thm:Eu_approx} applied to $\Theta$ replaced by $\frac{1}{2} \Theta^{+}$ we get
\begin{equation*}
\capa(C_w^{+}(\alpha)) \leq \frac{\ell(\alpha)}{(1-\epsilon)w} + \frac{3}{2}\log(\tfrac{1}{2}\Theta^{+}) +2,
\end{equation*}
with $\epsilon = \exp(-\frac{3}{4}\Theta^{+}) \leq \exp(-\frac{3}{2}\pi)$, where the upper bound stems from the fact that we are still working under the hypothesis $\Theta^{+}\geq 2\pi$.

We can eliminate the undesirable factor $(1-\epsilon)$ in the denominator by replacing the pasted test function $u$ on the truncated half collar with $u'=(1-\epsilon)u+\epsilon$. This diminishes its energy by a factor $(1-\epsilon)^2$. On the remaining thin half collar, use the distance function $u''$ that grows linearly from $0$ to $\epsilon$. Its energy is $\epsilon\ell(\alpha)/w$ up to an error term of order $\epsilon^2$. This error is compensated by the rough estimation of the additive constant $2$. The result is the inequality 
\begin{equation*}
\capa(C_w^{+}(\alpha)) \leq \frac{\ell(\alpha)}{w} + \frac{3}{2}\log(\tfrac{1}{2}\Theta^{+}) +2
\label{eq:capCwplus1}
\end{equation*}
which holds again on the unscaled surface.

For the case where $\Theta^{+} \leq 2\pi$ we use the test function from Theorem \ref{thm:mixed_simple} on  $C^{+}_w(\alpha)$ which yields 
\begin{equation*}
\capa(C_w^{+}(\alpha)) \leq  \frac{\ell(\alpha)}{w} + \frac{\Theta^{+}}{2}.
 \label{eq:capCwplus2}
\end{equation*}
We merge the two cases into the simplified inequality
\begin{equation}
\capa(C_w^{+}(\alpha)) \leq \frac{\ell(\alpha)}{w} + \frac{3}{2}\log(\Theta^{+} + \pi) +1
 \label{eq:capCwplus3}
\end{equation}
which now holds for any $\Theta^{+} \geq 0$.

For $\capa(C_w^{-}(\alpha))$ we have the analogous inequality. Using that $\capa(C_w(\alpha)) \leq \frac{1}{4}(\capa(C_w^{-}(\alpha)) + \capa(C_w^{+}(\alpha))$ and that the logarithm function is concave we end up with the following estimate for the collar form $\duc{\alpha}$, where on the right-hand side we use \eqref{eq:wl} and \eqref{eq:Theta2g2}:
\begin{equation}
E(\duc{\alpha}) < \capa(C_w(\alpha)) \leq \frac{\ell(\alpha)}{2w} + \frac{3}{4} \log\left(\Theta\right) + \frac{1}{2} < \frac{2 \ell(\alpha)}{\sy(S)}  + \frac{3}{4} \log(g) + \frac{5}{2}.
\label{eq:Ealphaduc}
\end{equation}
This is Theorem \ref{thm:Jac_energy_H2g-2_intro}. 

Since by Lemma \ref{lem:systatp} the systole of $S$ is non-separating and straight we can apply this inequality to it and get part  i) of Theorem \ref{thm:Jac_H(2g-2)_intro}. The inequalities in part ii) follow by applying the length estimates in Theorem \ref{thm:lengths_collars} iii) and Lemma \ref{L:dualcollarbasis}. Here the resulting lattice vectors may again be ordered by length without weakening the stated bounds. 

We finish this paragraph with the following compendium to Theorem \ref{thm:Jac_energy_H2g-2_intro} which is a rephrasing of \eqref{eq:Ealphaduc}:

\begin{thm}[Collar forms in $\mathcal{H}(2g-2)$] Assume $S \in \mathcal{H}(2g-2)$. Let $\alpha \in H_1(S, \Z)$ be a non-separating simple closed straight curve that passes through the cone point $p$. Let $\Theta=4\pi(g-1)$ be the essential cone angle at $p$. Then
\begin{equation*}
    \| \mathbf{v}_\alpha \|^2 =  E(\duc{\alpha}) \leq  \frac{2 \ell(\alpha)}{\sy(S)} + \frac{3}{4} \log(g) + \frac{5}{2} .
  \end{equation*} 
\label{thm:Jac_energy_H2g-2}
\end{thm}

\section{Appendix: Harmonic function on a disk segment }

We deal with the following question. Consider the circle sector $D_\epsilon$ given in polar coordinates by
\[
D_\epsilon
=\{(r,\phi): \epsilon \leq r \leq 1,\;0 \leq \phi \leq \Theta \},  
\]
endowed with the Euclidean metric $ds^2 = dr^2 + r^2 d \phi^2$. Here, $r$ denotes the radius and $\phi$ the angle. The harmonic function
\[
v(r,\phi) = 1-\frac{\log(r)}{\log(\epsilon)}
\]
on $D_{\epsilon}$ is an energy minimizer for the boundary conditions $v(\epsilon, \phi)=0$, $v(1,\phi)=1$ (and free boundary conditions on the remaining sides). Its energy is equal to $\Theta / \log(1/\epsilon)$ and goes to zero as $\epsilon \to 0$. Now assume that we attach a rectangle $B_{\epsilon} = \{(r,t) \mid \epsilon \leq r \leq 1, 0\leq t \leq b\}$ (some $b >0$) with the flat metric $ds^2= dr^2 + dt^2$ along one of the radial sides of $D_{\epsilon}$, say the one with $\phi = 0$. The minimizer for the analogous problem on $B_{\epsilon}$ is 
\[
w(r,t) = \frac{r - \epsilon}{1 - \epsilon}.
\]
If we interpolate, at minimal cost, the function $v$ so that it matches with $w$ along the common side of $B_{\epsilon}$ and $D_{\epsilon}$ and remains unaltered on the other radial side, then how much will its energy increase, and for which $\epsilon$ will the new energy be  as small as possible?

Thus, we are led to the Dirichlet problem of finding a harmonic function $u = u(r,\phi)$ on $D_{\epsilon}$ that satisfies the boundary conditions
\begin{equation}
\begin{gathered}
u(\epsilon,\phi)=0,
\qquad
u(1,\phi)=1,\\
u(r,0)=\frac{r-\epsilon}{1-\epsilon},
\qquad
u(r,\Theta)=1 - \frac{\log(r)}{\log(\epsilon)}.
\end{gathered}
\label{eq:DirichletDe}
\end{equation}
A precise answer as to for which $\epsilon$ the solution to this problem has the smallest possible energy does not seem easy to formulate. However, numerical experiments showed that taking $\epsilon = \exp\left(-\frac{3\Theta}{2} \right)$ is close to optimal (see the remarks following \eqref{eq:Cn}).  With this in mind, we prove the following  which is a key element in the proof of Theorem \ref{thm:Jac_H(2g-2)_intro}.
\begin{thm} Assume $\Theta\geq \pi$ and let $ \epsilon = \exp\left(-\frac{3\Theta}{2} \right)$. Then the harmonic function $u = u_{\epsilon}$ on $D_{\epsilon}$ subject to the boundary conditions \eqref{eq:DirichletDe}   satisfies 
\begin{equation}
         \frac{1}{2}  \log \Theta  \leq         E(u_{\epsilon}) \leq   \frac{3}{4} \log(\Theta) + 1.
\end{equation}
\label{thm:Eu_approx}
\end{thm} 
\begin{proof}
Let, in the beginning, $0< \epsilon <1$ not yet be related to $\Theta$ and set 
\begin{equation*}
a = \log\left(\frac{1}{\epsilon}\right).
\end{equation*}
Via the conformal mapping $(r,\phi) \mapsto (x,y)$ given by
\begin{equation*}
x=\frac{\pi}{a}(\Theta - \phi), \qquad y=\frac{\pi}{a} \log( r)
\end{equation*}
we map $D_{\epsilon}$ onto the Euclidean rectangle
\begin{equation*}
R_a = [0, \frac{\pi\Theta }{a} \text{\@}] \times [-\pi, 0]. 
\end{equation*}
On $R_a$ the corresponding boundary conditions for the Dirichlet problem are then as follows, where we denote the pushed forward function again by $u$:
\begin{equation}
\begin{gathered}
u(x,-\pi)=0,
\qquad
u(x,0)=1,\\
u(0,y)=1+\frac{y}{\pi},
\qquad
u(\text{\@}\frac{\pi \Theta}{a},y)=f(y),
\end{gathered}
\label{eq:DirichletRa}
\end {equation}
with
\begin{equation}
f(y) = \frac{e^{y a / \pi} - e ^{-a}}{1 - e^{-a}}.
\label{eq:boundaryf}
\end{equation}
Since energy is a conformal invariant it suffices to prove the inequalities for the Dirichlet boundary problem \eqref{eq:DirichletRa}. For the latter we introduce the base harmonic functions

\begin{align*}
\varphi_0(x,y) &= 1 + \frac{y}{\pi} ,\\
\varphi_n(x,y) &=  \sinh(n x) \sin(ny) \frac{1}{\sinh(\tfrac{n \pi \Theta}{a} )}, \quad n=1,2,3,\dots
\end{align*}
Note that $\varphi_0$ is a solution to \eqref{eq:DirichletRa} with $f(y) = 1 + \frac{y}{\pi}$, and the other $\varphi_n$ solve the Dirichlet problem on $R_a$ with respect to the boundary conditions
\begin{equation}
\begin{aligned}
&\varphi_n(x,-\pi)=0,
\qquad&
&\varphi_n(x,0) =0,\\
&\varphi_n(0,y)=0,
\qquad&
&\varphi_n(\text{\@}\frac{\pi \Theta}{a},y)=\sin(n y).
\end{aligned}
\label{eq:phin}
\end {equation}
For the gradients
\begin{equation}
\begingroup
\renewcommand*{\arraystretch}{1.2}
\nabla \varphi_0(x,y) = 
\begin{pmatrix}
0\\
1/\pi
\end{pmatrix}, \qquad
\nabla \varphi_n(x,y) = 
\frac{n}{\sinh(\frac{n \pi \Theta}{a})}
\begin{pmatrix}
\cosh(n x) \sin(n y)\\
\sinh(n x) \cos(n y)
\end{pmatrix}
\endgroup
\end {equation}
straightforward integration yields
\begin{equation}
\begin{aligned}
&\int_{R_a}\Vert \nabla  \varphi_0 \Vert^2 dx dy = \frac{\Theta}{a},
\qquad
\int_{R_a}\Vert \nabla  \varphi_n \Vert^2 dx dy =\frac{n \pi}{2} \coth(\frac{n \pi \Theta}{a}), \quad n = 1,2,3,\dots
\\[6pt]
&\int_{R_a} \nabla \varphi_i \cdot \nabla \varphi_j dx dy =0,
\quad 
i, j \geq 0, i\neq j.
\end{aligned}
\label{eq:gradrelations}
\end {equation}
If now $f : [-\pi, 0] \to \R$ is any smooth function with $f(-\pi) = 0$, $f(0) = 1$ (we will return to $f$ as of \eqref{eq:boundaryf} shortly) then to solve the Dirichlet problem
\eqref{eq:DirichletRa}
we put
\begin{equation*}
g(y) = f(y) - \left(1+\frac{y}{\pi}\right )
\end{equation*}
and expand $g$ into the Fourier series
\begin{equation}
g(y) = \sum_{n=1}^{\infty} C_n \sin(n y), \qquad \text{with} \qquad C_n = \frac{2}{\pi} \int_{-\pi}^0 g(y) \sin (n y) dy, \quad n=1,2,3, \dots
\label{eq:intg}
\end{equation}
For smooth $f$, integration by parts gives $C_n=O(n^{-2})$, so the series is absolutely convergent. Together with \eqref{eq:phin} it follows that the function
\begin{equation}
u_f(x,y) = 1 + \frac{y}{\pi} + \sum_{n=1}^{\infty} C_n \varphi_n(x,y)
\end{equation}
is a solution to the Dirichlet problem \eqref{eq:DirichletRa}. Furthermore, $\sum_{n=1}^{\infty} n C_n^2<\infty$, so the harmonic series also converges in the energy norm. Thus, by \eqref{eq:gradrelations} its energy is
\begin{equation}
E(u_f) = \int_{R_a}\Vert \nabla u_f \Vert^2 = \frac{\Theta}{a} + \frac{\pi}{2}\sum_{n=1}^{\infty}n C_n^2\,  \coth\left(\frac{n \pi \Theta}{a}\right)
\label{eq:Euf1}
\end{equation}
We are now returning to $f$ as in \eqref{eq:boundaryf}. Then
\begin{equation}
g(y) = \frac{e^{y a / \pi} - e ^{-a}}{1 - e^{-a}} -\left(1+\frac{y}{\pi}\right).
\end{equation}
Integration by parts on the right hand side in \eqref{eq:intg} yields
\begin{equation}
C_n = \frac{2}{n \pi} \frac{a^2}{(a^2 + n^2 \pi^2)} \frac{1-(-1)^n e^{-a}}{1-e^{-a}}.
\label{eq:Cn}
\end{equation}
%
The energy given by \eqref{eq:Euf1} and \eqref{eq:Cn} is now a function of $a = -\log(\epsilon)$. Its minimum is difficult to determine explicitly, but numerical tests show that the choice
\begin{equation}
\boxed{a = -\log(\epsilon) = \frac{3}{2} \Theta}
\end{equation}
is close to optimal for the tested values of $\Theta \geq \pi$. Thus, we let now $a$ be tied to $\Theta$ in this way. The energy becomes
%
\begin{equation}
E(u_f) = \frac{2}{3} + \frac{2}{\pi}\sum_{n=1}^{\infty} h(n,\Theta) \tau(n,\Theta),
\label{eq:Euf2}
\end{equation}
with
%

\begin{equation}
h(n,\Theta) = \frac{1}{n}\left( 
\frac{\left(\frac{3 \Theta}{2}\right)^2}{\left(\frac{3 \Theta}{2}\right)^{2} + n^2 \pi^2}\right)^{\!\!2}, \qquad
\tau(n,\Theta) =\left(\frac{1-(-1)^n e^{-3\Theta/2}}{1-e^{-3\Theta/2}}\right)^{\!\!2}\!\coth\left(\frac{2 n \pi}{3}\right)
\end{equation}

We obtain manageable upper and lower bounds for $E(u_f)$ in the following way: We first note that
\begin{equation}
 1  < \tau(n,\Theta) \leq \tau(1,\pi) = 1.068\dots   \text{ \ \ for all \ \ }      \Theta \geq \pi  \text{\ \ and \ }         n = 1,2,3,\dots . 
\label{eq:est_tau}
\end{equation}
This follows because $\coth(2n\pi/3)$ decreases with $n$, while the squared factor preceding it is $1$ for even $n$ and $\coth^2(3\Theta/4)$ for odd $n$. The latter decreases with $\Theta$, whereas $\tau(2k,\Theta)$ is independent of $\Theta$. Hence the maximum is attained at $n=1$, $\Theta=\pi$. The restriction to $\Theta\geq\pi$ is from the hypothesis of Theorem \ref{thm:Eu_approx}.

Next, we estimate the sum over the $h(n,\Theta)$ using the integral comparison theorem
\begin{equation}
\int_1^{\infty}h(x,\Theta) dx \leq \sum_{n=1}^{\infty}h(n,\Theta) \leq h(1,\Theta) + \int_1^{\infty}h(x,\Theta) dx
\label{eq:intcomparison}
\end{equation}
It holds because $h(x,\Theta)$ is a monotone decreasing function of $x \in [1, \infty)$. The function $x \mapsto h(x, \Theta)$ has the elementary antiderivative
\begin{equation}
\int h(x,\Theta) dx = \frac{1}{2}\left(\frac{1}{1+ b^2 x^2} + \log\left(\frac{x^2}{1+b^2 x^2}\right) \right) + \text{const.} \quad \text{with} \quad b= \frac{2 \pi}{3 \Theta}
\end{equation}
and the above integral becomes
\begin{equation}
\int_1^{\infty}h(x,\Theta) dx = \frac{1}{2}\left(\log\left(1+\frac{1}{b^2}\right) - \frac{1}{1+b^2}\right).
\label{eq:int1infty}
\end{equation}
For the energy in \eqref{eq:Euf2} we get, using \eqref{eq:intcomparison} and  \eqref{eq:int1infty}, for the lower bound:
\begin{equation}
E(u_f) \ge \frac{2}{3} + \frac{1}{\pi}\left(
\log\left(1+\left(\tfrac{3 \Theta}{2 \pi}\right)^2\right) - \frac{1}{1+\left(\frac{2 \pi}{3 \Theta}\right)^2} 
\right)
>
\frac{1}{2}\log(\Theta),
\end{equation}
and with \eqref{eq:est_tau} for the upper bound:
\begin{equation}
E(u_f) \leq\frac{2}{3}+ \frac{1.07}{\pi} \left(\log\left(1 + \left(\frac{3 \Theta}{2 \pi}\right)^2\right) + 1\right) < \frac{3}{4}\log(\Theta) + 1.
\end{equation}
The inequalities on the right are elementary simplifications. This completes the proof of Theorem \ref{thm:Eu_approx}.
\end{proof}

\vspace{1cm}

\noindent Peter Buser \\
\noindent Department of Mathematics, Ecole Polytechnique F\'ed\'erale de Lausanne\\
\noindent Station 8, 1015 Lausanne, Switzerland\\
\noindent e-mail: \textit{peter.buser@epfl.ch}\\
\\
\noindent Eran Makover\\
\noindent Department of Mathematics, Central Connecticut State University\\
\noindent 1615 Stanley Street, New Britain, CT 06050, USA\\
\noindent e-mail: \textit{makovere@ccsu.edu}\\
\\
\noindent Bjoern Muetzel \\
\noindent Department of Mathematics, Eckerd College \\
\noindent 4200 54th avenue South, St. Petersburg, FL 33711, USA\\
\noindent e-mail: \textit{bjorn.mutzel@gmail.com}\\

\end{document}